\documentclass[12pt]{article}
\usepackage{amssymb,amsmath,amsthm}
\usepackage{enumitem}
\setlist[enumerate]{font=\upshape}
\usepackage{booktabs}
\usepackage{placeins}
\usepackage{microtype}
\usepackage{xurl}
\usepackage{authblk}
\usepackage{fancyhdr}
\usepackage[hidelinks]{hyperref}
\newtheorem{thm}{Theorem}[section]

\newtheorem{prop}[thm]{Proposition}
\newtheorem{cor}[thm]{Corollary}
\newtheorem{lemma}[thm]{Lemma}

\theoremstyle{remark}

\theoremstyle{plain}
\newtheorem{example}[thm]{Example}
\DeclareMathOperator{\cod}{cod}
\DeclareMathOperator{\Irr}{Irr}

\DeclareMathOperator{\core}{core}
\newcommand{\codnl}{\operatorname{cod}_{\mathrm{nl}}}

\newcommand{\C}{\mathbf C}
\newcommand{\F}{\mathbb{F}}
\newcommand{\Fi}{\Phi}
\newcommand{\Ord}{\operatorname{Ord}}
\newcommand{\ord}{\operatorname{ord}}

\title{Finite groups of non-prime-power order with two nonlinear character codegrees}
\author[a]{Jiwei Zheng}
\author[a]{Heng Lv\thanks{Corresponding author: \texttt{lvh529@163.com}}}
\affil[a]{School of Mathematics and Statistics, Southwest University,
	Chongqing 400715, P.R. China}
\date{}

\begin{document}
\maketitle

\begin{abstract}
For an irreducible complex character $\chi$ of a finite group $G$, 
its codegree is $\cod(\chi)=|G:\ker\chi|/\chi(1)$. 
We characterize finite groups of non-prime-power order whose nonlinear irreducible characters have exactly 
two distinct codegrees. 
\end{abstract}

\section{Introduction}

Let $G$ be a finite group, and let $\Irr(G)$ denote its irreducible complex characters. For $\chi\in\Irr(G)$, 
the codegree of $\chi$ is $\cod(\chi)=|G:\ker\chi|/\chi(1)$. 
We write $\cod(G)=\{\cod(\chi):\chi\in\Irr(G)\}$ and $\codnl(G)=\{\cod(\chi):\chi\in\Irr(G),\ \chi(1)>1\}$ for
 the sets of all character codegrees and of nonlinear character codegrees, respectively. 

Groups with few character codegrees have received considerable attention. 
Alizadeh et al.~\cite{alizadehGroupsFewCodegrees2019,alizadehCorrigendumFewCodegrees2022} 
studied groups with at most three codegrees, all of which are solvable. 
Chen and Lewis~\cite{chenLewisMpGroups2026} proved that such groups are also monomial.

Liu and Yang classified the nonsolvable groups with four codegrees~\cite{liuNonsolvableGroupsFour2021} 
and those with five codegrees~\cite{liuNonsolvableGroupsFive2021}. 
Liu and Song~\cite{liuSongSolvableFourCodegrees2025} studied solvable groups with four codegrees, 
while Zeng et al.~\cite{zengFiniteGroupsNonprimepower2025} classified the groups of non-prime-power 
order with exactly four codegrees. Sayanjali, Akhlaghi and Khosravi~\cite{sayanjaliCodegreesFiniteGroups2020} 
considered groups with at most five codegrees under restrictions on their prime divisors.

For $p$-groups, Du and Lewis~\cite{duCodegreesNilpotenceClass2016} showed that three codegrees force 
nilpotence class at most two, and Li and Qu~\cite{liFiniteGroupsThreeCodegrees2024} obtained a structural 
characterization of this case. Croome and Lewis~\cite{croomeGroupsExactlyFour2020} established class bounds 
for $p$-groups with four codegrees under additional hypotheses; 
Moret\'o~\cite{moretoCharacterDegreesCodegrees2022} subsequently improved some of these bounds.

The set of nonlinear codegrees has also been studied. Qian and Zeng~\cite{qianFiniteGroupsWhich2023} 
classified the nonnilpotent groups with exactly one nonlinear codegree. 
Yang and Zeng~\cite{yangZengThreeNonlinearCodegrees2024} classified the nonsolvable groups 
with exactly three nonlinear codegrees. Qian and Zeng~\cite{qianFiniteGroupsWhich2024} also classified groups 
in which distinct nonlinear irreducible characters have distinct codegrees. 
Zarezadeh, Khosravi and Akhlaghi~\cite{zarezadehCoprimeNonlinearCodegrees2026} proved that groups with 
at most two nonlinear codegrees are solvable, and studied groups with at least two pairwise coprime 
nonlinear codegrees; in the latter situation one has $\vert\codnl(G)\vert=2$.

Building on these results, in this paper we characterize finite groups of non-prime-power order whose 
nonlinear irreducible characters have exactly two distinct codegrees.
Before stating our main results, we introduce some of the notions used in them. 
For a finite group~$G$, we write $h(G)$ for the Fitting height of~$G$ and $c(G)$ for the nilpotence class of~$G$.
For $n\geq3$, we write $Q_{2^n}$ and $D_{2^n}$ for the generalized quaternion group and the dihedral group 
of order~$2^n$, respectively.
We write $C_p$ for the cyclic group of prime order~$p$, and $C_p^n$ for the direct product of $n$ copies of~$C_p$, an elementary abelian group of order~$p^n$.
For a finite group~$G$, we put $G^\#=G\setminus\{1\}$ and $\Irr(G)^\#=\Irr(G)\setminus\{1_G\}$, 
where $1_G$ is the principal character. The Frattini subgroup~$\Phi(G)$ is the intersection of all maximal 
subgroups of~$G$. A nonabelian $p$-group~$P$ is special if $P'=Z(P)=\Phi(P)$, 
and extraspecial if this common subgroup has order~$p$.
The symbol~$2^{1+4}_-$ in family~\textup{(\ref{fam:half-transitive})} denotes the extraspecial group 
of order~$32$ of minus type, namely the central product of $D_8$ and $Q_8$. 
A special $p$-group~$P$ is semi-extraspecial if $P/M$ is extraspecial for every maximal subgroup~$M$ of~$P'$. 
A semi-extraspecial $p$-group~$P$ is ultraspecial if $|P:P'|=|P'|^2$. Throughout the main theorems, 
$p$, $q$, $r$, and $t$ denote primes.

Suppose that a group $A$ acts on a group $B$, and let $\theta\in\Irr(B)$ and $D\leq B$. 
For convenience we introduce the following notation:
\begin{enumerate}[label=(\arabic*)]
  \item $\core_A(D)=\bigcap_{a\in A}D^a$;
  \item $\core_A(\theta)=\bigcap_{a\in A}\ker(\theta)^a$;
  \item $A_\theta=\{a\in A:\theta^a=\theta\}$ where $\theta^a(b)=\theta(b^a)$ for all $b\in B$;
  \item $f_A(\theta)=\dfrac{|B:\core_A(\theta)|}{\theta(1)}$.
\end{enumerate}

\begin{thm}\label{thm:classification}
Let $G$ be a finite group of non-prime-power order. Then $|\codnl(G)|=2$ if and only if $G$ is one of the following groups:
\begin{enumerate}[label=(\arabic*),ref=\arabic*]
\item\label{fam:nilpotent}
$G=P\times E$, where $P$ is a $p$-group with exactly one nonlinear
character codegree (see the characterization in \cite{zhengLvOneNonlinearCodegree2026}),
and $E\ne1$ is an elementary abelian $r$-group with $r\ne p$.

\item\label{fam:quaternion}
$G=N\rtimes P$ is a Frobenius group, where $P\cong Q_8$ and
$N\cong C_q^2$ for some odd prime $q$.

\item\cite[Theorem A(4)]{zengFiniteGroupsNonprimepower2025}\label{fam:half-transitive}
$G=N\rtimes P$ with
\[
(P,N)\in
\left\{
(D_8,C_3^2),\;
(SmallGroup(16,13),C_5^2),\;
(2^{1+4}_-,C_3^4)
\right\},
\]
and $\C_P(x)$ is a nonnormal subgroup of $P$ of order $2$
for every $x\in N^\#$.

\item\label{fam:abelian-centralizer}
$G=N\rtimes R$, where $R$ is abelian and $N$ is an elementary
abelian $q$-group. The subgroup $C:=\C_R(N)\ne1$ is an elementary
abelian $r$-group, where $r=q$ is allowed. Moreover, $R/C$ is
cyclic and acts fixed-point-freely on $N$, and $N$ is a
homogeneous $\F_q[R]$-module.

\item\label{fam:abelian-noncoprime}
$G=N\rtimes R$, where $N$ is an abelian $q$-group and
$R=Z_0\times H$. Here $Z_0\ne1$ is an elementary abelian
$q$-group, $H$ is cyclic, $|H|$ divides $q-1$, and $H$ acts
faithfully on every $G$-chief factor in $N/\Fi(N)$.
In addition, 
\[
\{|N:\core_R(\lambda)|:1\ne\lambda\in\Irr(N)\}=\{q,q^2\},
\]
and $R_\lambda=1$ whenever $|N:\core_R(\lambda)|=q^2$.

\item\label{fam:abelian-frobenius}
$G=N\rtimes H$ is a Frobenius group with cyclic complement $H$
and abelian $q$-group kernel $N$, and one of the following holds:
\begin{enumerate}[label=(\theenumi\alph*),ref=\theenumi\alph*]
\item\label{fam:abelian-frobenius-elementary}
$N$ is elementary abelian, and the $G$-chief factors below $N$
fall into exactly two isomorphism classes.
\item\label{fam:abelian-frobenius-exponent}
$\exp N=q^2$, and all $G$-chief factors below $N$ are isomorphic
as $\F_q[H]$-modules;
\end{enumerate}

\item\label{fam:nonabelian-frobenius}
$G=N\rtimes H$ is a Frobenius group with cyclic complement $H$
and nonabelian $q$-group kernel $N$, and one of the following holds:
\begin{enumerate}[label=(\theenumi\alph*),ref=\theenumi\alph*]
\item\label{fam:nonabelian-frobenius-ultraspecial}
$G/N'$ belongs to \textup{(\ref{fam:abelian-frobenius})}, and
$N/\ker(\theta^G)$ is an ultraspecial group of order $q^{3d}$
for every nonlinear $\theta\in\Irr(N)$;
\item\label{fam:nonabelian-frobenius-homogeneous}
$|\codnl(G/N')|=1$, and $f_H(\theta)$ is constant for all nonlinear $\theta\in\Irr(N)$.

\end{enumerate}

\item\label{fam:non-frobenius}
$G=N\rtimes H$, where $H$ is a cyclic $q'$-group and $N$ is a
special $q$-group. Put $S=C_H(N')>1$ and $d=\ord_{|H|}(q)$.
$H/S$ acts fixed-point-freely on $N'$; $N/N'$ is a 
homogeneous $\F_q[H]$-module and $H$ acts fixed-point-freely on $N/N'$. 
\begin{enumerate}[label=(\theenumi\alph*),ref=\theenumi\alph*]
	\item\label{fam:non-frobenius-semi-extraspecial} $N$ is a semi-extraspecial $q$-group and $N'$ is a homogeneous $\F_q[H/S]$-module.
	\item\label{fam:non-frobenius-degenerate} $N/N'$ is an irreducible $\F_q[H]$-module. For every maximal subgroup $M$ of $N'$, put $|N':\core_H(M)|=q^{b_M}$. Then $2b_M\le d$ and
	\[
	N/M\cong E_M\times C_q^{d-2b_M},
	\]
	where $E_M$ is an extraspecial $q$-group of order $q^{2b_M+1}$.
	Moreover, $d-2b_M>0$ for at least one maximal subgroup $M$ of $N'$.
\end{enumerate}

\item\cite[Theorem A(6)]{zengFiniteGroupsNonprimepower2025}\label{fam:height-three}
$G$ has a normal series $1<V<K<G$ such that $G/V$ is a
Frobenius group whose complement has prime order $t$ and whose
kernel $K/V$ has prime order
\[
q=\frac{r^{tk}-1}{r^k-1}.
\]
Moreover, $K$ is a Frobenius group with elementary abelian
kernel $V$ of order $r^{tk}$, and $V$ is a minimal normal
subgroup of $K$.
\end{enumerate}
\end{thm}

\begin{table}[ht]
\centering
\caption{Nonlinear character codegrees and examples for the families.}
\label{tab:families}
\small
\begin{tabular}{@{}llll@{}}
\toprule
Family & $h(G)$ & $\codnl(G)$ & Examples (\texttt{SmallGroup} IDs)\\
\midrule
\textup{(\ref{fam:nilpotent})} & 1
& $\{p^m,p^mr\}$, $\codnl P=\{p^m\}$
& $C_3\times D_8$ $(24,10)$\\

\textup{(\ref{fam:quaternion})} & 2
& $\{4,q^2\}$
& $C_3^2\rtimes Q_8$ $(72,41)$\\

\textup{(\ref{fam:half-transitive})} & 2
& $\{4,18\},\{8,50\},\{8,162\}$
& $(72,40)$, $(400,207)$, $3^4\rtimes2^{1+4}_-$\\

\textup{(\ref{fam:abelian-centralizer})} & 2
& $\{q^c,q^cr\}$
& $C_3\rtimes C_4$ $(12,1)$, $A_4\times C_2$ $(24,13)$\\

\textup{(\ref{fam:abelian-noncoprime})} & 2
& $\{q,q^2\}$
& $C_9\rtimes C_6$ $(54,6)$, $C_3^2\rtimes C_6$ $(54,5)$\\

\textup{(\ref{fam:abelian-frobenius-elementary})} & 2
& $\{q^d,q^{2d}\}$
& $C_5^2\rtimes C_4$ $(100,12)$\\

\textup{(\ref{fam:abelian-frobenius-exponent})} & 2
& $\{q^d,q^{2d}\}$
& $D_{18}$ $(18,1)$\\

\textup{(\ref{fam:nonabelian-frobenius})} & 2
& $\{q^d,q^k\}$, $k>d$
& $(192,1023)$\\

\textup{(\ref{fam:non-frobenius-semi-extraspecial})} & 2
& $\{q^d,|S|q^{a+e}\}$
& $\mathrm{SL}(2,3)$ $(24,3)$, $(216,86)$\\

\textup{(\ref{fam:non-frobenius-degenerate})} & 2
& $\{q^d,|S|q^d\}$
& $G_0$ (Example~\ref{ex:G0}), $|G_0|=2304$\\

\textup{(\ref{fam:height-three})} & 3
& $\{q,t\,r^{tk}\}$
& $S_4$ $(24,12)$, $(168,43)$\\
\bottomrule
\end{tabular}

\smallskip
\begin{minipage}{\textwidth}
\small
Here $c=\ord_{|R/C|}(q)$ in family~\textup{(\ref{fam:abelian-centralizer})} and $d=\ord_{|H|}(q)$ 
in families~\textup{(\ref{fam:abelian-frobenius})--(\ref{fam:non-frobenius})}. 
In family~\textup{(\ref{fam:nonabelian-frobenius-ultraspecial})}, $k=2d$; 
in family~\textup{(\ref{fam:nonabelian-frobenius-homogeneous})}, 
$q^k$ is the common value of $f_H(\theta)$ for nonlinear $\theta\in\Irr(N)$. 
In the two rows of family~\textup{(\ref{fam:non-frobenius})}, $S=C_H(N')$; 
in row~\textup{(\ref{fam:non-frobenius-semi-extraspecial})}, $|N:N'|=q^{2a}$ and $e=\ord_{|H/S|}(q)$, 
with $e=1$ when $H=S$. 
\end{minipage}
\end{table}

\FloatBarrier

\section{Preliminaries}\label{sec:preliminaries}

Our notation follows Isaacs~\cite{isaacsCharacterTheoryFinite1976} for character theory 
and Huppert~\cite{huppertEndlicheGruppen1967} for group theory. For a finite group $G$ and $N \leq G$, we write
$\Irr(G \mid N) = \{\chi \in \Irr(G) : N \nsubseteq \ker(\chi)\}$. In particular,
we write $\Irr_1(G) = \Irr(G \mid G')$. We set  $\cod(G \mid N) = \{\cod(\chi) : \chi \in \Irr(G \mid N)\}$.
We denote by $\mathrm{Sol}(G)$ the solvable radical of~$G$, that is, its largest solvable normal subgroup, 
and put $\Ord(G)=\{o(g):g\in G\}$, where $o(g)$ is the order of the element~$g$. 
For an $p$-group~$P$ and an integer~$t\geq0$,
 $\mho_t(P)=\langle x^{p^t}:x\in P\rangle$  and $\Omega_t(P)=\langle x\in P:x^{p^t}=1\rangle$. 
 Write $\gamma_2(P)=[P,P]$ and $\gamma_{i+1}(P)=[\gamma_i(P),P]$ for $i\geq 2$ to denote the terms of the lower 
 central series of~$P$.
\subsection{Known results and Fitting height}\label{subsec:known-results-height}

We collect basic properties of character codegrees and known structural results for groups with few nonlinear 
codegrees. At the end of this subsection we prove that the Fitting height of a solvable group  
$G$ is at most $|\codnl(G)|+1$.

\begin{lemma}[{\cite[Lemmas 2.2 and 2.4]{duCodegreesNilpotenceClass2016}}]\label{lem:du}
	Let $G$ be a finite group. Then the following hold:
	\begin{enumerate}[label=(\arabic*)]
		\item $\Ord(G/G')\subseteq \cod(G)$.
		\item $\cod(G)=\{1,p\}$ if and only if $G$ is a elementary abelian $p$-group.
	\end{enumerate}
\end{lemma}

\begin{lemma}[{\cite[Theorem A]{qianCodegreesIrreducibleCharacters2007}; 
	see also \cite[Lemma 2.4]{qianFiniteGroupsWhich2023}}]\label{lem:sylow}
	Let $G$ be nonabelian and let $p\in\pi(G)$. If $p$ divides none of the elements of $\codnl(G)$, 
	then a Sylow $p$-subgroup of $G$ acts fixed-point-freely on $G'$.
\end{lemma}

\begin{lemma}[{\cite[Lemma 2.5, Proposition 2.3]{qianFiniteGroupsWhich2023}}]\label{lem:nilone}
	Let $G$ be a finite group. 
	\begin{enumerate}[label=(\arabic*)]
		\item If $G$ is nilpotent and $|\codnl(G)|=1$, then $G$ is a $p$-group 
	
		\item If $p$ is the smallest prime divisor of $|G:G'|$, 
		then $p\notin\codnl(G)$. 
		In particular, if $P$ is a $p$-group and $\codnl(P)=\{p^m\}$, then $m\geq2$.
	\end{enumerate}
\end{lemma}

\begin{lemma}[{\cite[Theorem A]{qianFiniteGroupsWhich2023}}]\label{cod1}
Let $G$ be a nonnilpotent group. Then $|\codnl(G)|=1$
if and only if $G=R\rtimes G'$ is a Frobenius group with complement $R$ and kernel $G'$, 
where $R$ is a cyclic Hall $p'$-subgroup of $G$, and $G'$ is an elementary abelian Sylow $p$-subgroup of $G$. 
Moreover, $G'$ is a homogeneous $\F_p[R]$-module. In this case, all irreducible constituents of $G'$ have the 
same dimension $a$, and
$\codnl(G)=\{p^a\}$.
\end{lemma}

\begin{lemma}[{\cite[Main theorem]{zhengLvOneNonlinearCodegree2026}}]\label{lem:p-group-one-codegree}
Let $G$ be a finite nonabelian $p$-group, and let $a$ be a positive integer. Then $\codnl(G)=\{p^a\}$ if and only if $G$ has nilpotence class~$2$, $G'$ is elementary abelian, and the following conditions hold for every maximal subgroup~$M$ of~$G'$. Write $Z(G/M)=R_M/M$, $|G:R_M|=p^{2d_M}$, and $\exp(R_M/M)=p^{e_M}$. Then
\begin{enumerate}[label=(\arabic*)]
\item $G'/M\leq\mho_{e_M-1}(Z(G/M))$;
\item $d_M+e_M=a$.
\end{enumerate}
\end{lemma}

\begin{lemma}[{\cite{qianCodegreesIrreducibleCharacters2007}; see also \cite[Lemma 2.2]{zengFiniteGroupsNonprimepower2025}}]\label{lem:basic}
	Let $\chi\in\Irr(G)$. Then:
	\begin{enumerate}[label=(\arabic*)]
		\item If $N\trianglelefteq G$ and $N\leq\ker\chi$, then the codegree of the character of $G/N$ naturally afforded by $\chi$ equals $\cod(\chi)$. Consequently,
		\[
		\codnl(G/N)\subseteq\codnl(G).
		\]
		\item $|G:\ker\chi|\leq\cod(\chi)^2$, with equality if and only if $\chi=1_G$.
		\item If $M$ is subnormal in $G$ and $\psi$ is an irreducible constituent of $\chi_M$, then
		\[
		\cod(\psi)\mid\cod(\chi)
		\]
	\end{enumerate}
\end{lemma}

\begin{lemma}[{\cite[Lemma 2.5]{zengFiniteGroupsNonprimepower2025}}]\label{lem:direct}
	Let $G=A\times B$, $\alpha\in\Irr(A)$, and $\beta\in\Irr(B)$. If
	\[
	|Z(\alpha)/\ker\alpha|\quad\text{and}\quad |Z(\beta)/\ker\beta|
	\]
	are coprime, then
	\[
	\cod(\alpha\times\beta)=\cod(\alpha)\cod(\beta).
	\]
	In particular, if $(|A|,|B|)=1$, then
	\[
	\cod(G)=\{\cod(\alpha)\cod(\beta):\alpha\in\Irr(A),\ \beta\in\Irr(B)\}.
	\]
\end{lemma}

\begin{lemma}[{\cite[Lemma 2.6]{zengFiniteGroupsNonprimepower2025}}]\label{lem:divide}
	Let $V=V_1\times\cdots\times V_t\trianglelefteq G$, where the $V_i$ are pairwise nonisomorphic abelian minimal normal subgroups of $G$. Suppose that $\lambda=\lambda_1\times\cdots\times\lambda_t$ with $\lambda_i\neq1_{V_i}$ for every $i$. Then for each $\chi\in\Irr(G\mid\lambda)$,
	\[
	\ker\chi\cap V=1\qquad\text{and}\qquad |V|\mid\cod(\chi).
	\]
\end{lemma}

\begin{lemma}[{\cite[Lemmas 2.10--2.13]{zengFiniteGroupsNonprimepower2025}}]\label{lem:frob}
	Let $G=N\rtimes H$, where $H$ is cyclic and $N$ is nilpotent.
	\begin{enumerate}[label=(\arabic*)]
		\item The action of $H$ on $N/\Phi(N)$ is fixed-point-free if and only if its action on $N/N'$ is 
		fixed-point-free \cite[Lemma 2.10]{zengFiniteGroupsNonprimepower2025}. If, in addition, $N$ is abelian 
		and $(|H|,|N|)=1$, this is equivalent to the action of $H$ on $N$ being fixed-point-free: for $h\in H$, 
		one has $N=C_N(h)\times[N,h]$, so $C_N(h)\neq1$ implies $C_N(h)\not\leq\Phi(N)$. (Without the assumption 
		that $N$ is abelian, the latter equivalence need not hold; for example, it fails in $\mathrm{SL}(2,3)$.)
		\item If $H$ acts fixed-point-freely on $N$, then every chief factor of $G$ contained in $N$ has order 
		$q^d$, where $d=\operatorname{ord}_{|H|}(q)$. If $H\cong Q_8$ acts fixed-point-freely on $N$, 
		then every such chief factor has order $q^2$.
		\item Suppose $G$ is a Frobenius group with elementary abelian $q$-group kernel $V$, 
		and $V$ is a homogeneous $\F_q[H]$-module. If $H$ is cyclic, then every nonzero 
		cyclic $\F_q[H]$-submodule of $\Irr(V)$ is irreducible. If $H\cong Q_8$ and $V$ is reducible as 
		an $\F_q[H]$-module, there exists $\lambda\in\Irr(V)\setminus\{1_V\}$ such 
		that $|\langle\lambda^H\rangle|>q^2$.
		\item Suppose $G$ is a Frobenius group with kernel $A$, where $A$ is an abelian Sylow $q$-subgroup 
		and all chief factors of $G$ contained in $A$ are isomorphic. Then
		\[
		\cod(G\mid A)=\{q^{kd}:1\leq k\leq\log_q\exp(A)\},
		\]
		where $d=\operatorname{ord}_{|H|}(q)$ for a Frobenius complement $H$.
	\end{enumerate}
\end{lemma}

\begin{lemma}[{\cite[Lemma~2.7]{zarezadehCoprimeNonlinearCodegrees2026}}]\label{lem:two-codegrees-solvable}
Let $G$ be a finite group. If $|\codnl(G)|\leq2$, then $G$ is solvable.
\end{lemma}

\begin{lemma}[{\cite[Theorem~1.1]{qianCharacterCodegreesKernels2025}}]\label{lem:sol}
Let $\chi\in\Irr(G)$ and set $K=\ker(\chi)$, assume that
\begin{enumerate}[label=(\arabic*)]
\item either $K\nleq \operatorname{F}(G)$;
\item or $K=\operatorname{F}(G)<\mathrm{Sol}(G)$.
\end{enumerate}
Then $G$ admits an irreducible character $\xi$ such that $\ker(\xi)<K$ and $\cod(\xi)>\cod(\chi)$.
\end{lemma}

\begin{lemma}\label{hG}
Let $G$ be a solvable group and $b=\max\codnl(G)$. Then $b\notin \codnl(G/F(G))$ and $h(G)\leq |\codnl(G)|+1$.

\end{lemma}
\begin{proof}
Let $\chi\in\Irr_1(G)$ be such that $\cod(\chi)=b$. If $\chi\in\Irr_1(G/F(G))$, 
then $\ker(\chi)=F(G)$ or $\ker(\chi)\nleq F(G)$. By Lemma~\ref{lem:sol}, 
there exists $\xi\in\Irr(G)$ with $\cod(\xi)>\cod(\chi)$ and $\ker(\xi)<\ker(\chi)$,
contrary to the choice of $\chi$. Hence $\chi\notin\Irr_1(G/F(G))$, that is, $b\notin \codnl(G/F(G))$.
It follows that $|\codnl(G/F(G))|\leq |\codnl(G)|-1$. We prove the second assertion by induction on $|G|$.  
By the induction hypothesis,
\[
h(G)-1=h(G/F(G))\le\codnl(G/F(G))+1\le\codnl(G).
\]
\end{proof}

\subsection{Codegrees formulas}\label{subsec:codedegree-formulas-cores}

We first give a codegree formula for certain abelian-by-abelian semidirect products and specialize it to the case of an abelian minimal normal subgroup. We then express the indices of the cores of character kernels in terms of the irreducible constituents of a completely reducible module, and obtain a criterion for homogeneity. These formulas and criteria will be used repeatedly in the characterization of groups of Fitting height~$2$.

\begin{prop}\label{prop:formula}
	Let $G=N\rtimes R$, where $N$ is an abelian $q$-group, $R$ is abelian, 
	and $H$ is a Hall $q'$-subgroup of $R$ such that $C_N(H)=1$. 
	Let $1\neq \lambda \in \Irr(N)$ and $\C_{\lambda}=C_R(N/\core_R(\lambda))$.
	Then $R_\lambda\geq C_{\lambda}$ and
	\[
	\codnl(G)=\left\{|N:\core_R(\lambda)||R_\lambda:C_{\lambda}|m:
	1\neq\lambda\in\Irr(N),\ m\in\Ord(C_{\lambda})\right\}.
	\]
\end{prop}
\begin{proof}
	Since the action is coprime,
	\[
	N=[N,H]\times C_N(H)=[N,H],
	\]
	so $N\leq G'$. As $G/N\cong R$ is abelian, $G'=N$. Hence
	\[
	\Irr(G\mid G')=\bigcup_{1\neq\lambda\in\Irr(N)}\Irr(G\mid\lambda).
	\]
	Fix $1\neq\lambda\in\Irr(N)$. Extend $\lambda$ to $N\rtimes R_\lambda$ by $\widehat\lambda(nx)=\lambda(n)$. 
	Clifford theory and Gallagher's theorem give
	\[
	\Irr(G\mid\lambda)=\{(\widehat\lambda\beta)^G:\beta\in\Irr(R_\lambda)\},
	\qquad \chi(1)=|R:R_\lambda|.
	\]
	Let $\chi=(\widehat\lambda\beta)^G$ and $K=\ker\chi$. By Frobenius reciprocity, $[\chi_N,\lambda]\neq0$.
	Hence
	\[
	K\cap N=\ker(\chi_N)=\bigcap_{x\in R}\ker(\lambda^x)=\core_R(\lambda).
	\]
	
	We show that $K=\ker(\beta_{C_{\lambda}})\core_R(\lambda)$. Since $N=G'$, we have
	\[
	[K,G]\leq K\cap N=\core_R(\lambda).
	\]
	Let $\bar{G}=G/\core_R(\lambda)$. It follows that $\bar{K}\leq Z(\bar{G})$. 
	Coprime action gives $C_{\bar{N}}(\bar{H})=C_N(H)\core_R(\lambda)/\core_R(\lambda)=1$,
	 so $C_{\bar{N}}(\bar{G})=1$. Since $R$ is abelian, 
	\[
	\bar{K}\leq Z(\bar{G})=C_{\bar{R}}(\bar{N})=\overline{C_\lambda}.
	\]
	Hence $K\leq C_\lambda \core_R(\lambda)$. Since $\core_R(\lambda)\leq K$, 
	$C_\lambda$ fixes $\lambda$, so $C_\lambda\leq R_\lambda$. For $c\in C_\lambda$, the induced character formula gives 
	$\chi(c)=|R:R_\lambda|\beta(c)=\chi(1)\beta(c)$. Therefore $c\in K$ if and 
	only if $c\in \ker(\beta_{C_\lambda})$. It follows that $K\cap C_\lambda=\ker(\beta_{C_\lambda})$. 
	Thus 
	\[K=K\cap C_\lambda \core_R(\lambda)=(K\cap C_\lambda)\core_R(\lambda)=\ker(\beta_{C_\lambda})\core_R(\lambda).\]
	Then 
	\[
	\cod(\chi)=\frac{|N:\core_R(\lambda)|\,|R|}{|\ker(\beta_{C_\lambda})|\,|R:R_\lambda|}
	=|N:\core_R(\lambda)|\,|R_\lambda:C_\lambda|\,o(\beta_{C_\lambda}).
	\]
	Finally, since $R$ is abelian, as $\beta$ runs over $\Irr(R_\lambda)$ the restriction $\beta_{C_\lambda}$ 
	runs over $\Irr(C_\lambda)$, and $\{o(\mu):\mu\in\Irr(C_\lambda)\}=\Ord(C_\lambda)$. This proves the formula for $\codnl(G)$.
\end{proof}

\begin{cor}\label{cor:formula-chief}
	Let $K=V\rtimes M$, where $M$ is abelian, $V$ is an abelian minimal normal subgroup of $K$, and $V=K'\not\leq Z(K)$. Then
	\[
	\cod(K\mid V)=|V|\,\Ord(C_M(V)).
	\]
\end{cor}
\begin{proof}
	The group $O_q(M)$ acts trivially on the irreducible $\F_q[M]$-module $V$. 
	Thus the $q'$-part $M_{q'}$ acts nontrivially and irreducibly on $V$, so $C_V(M_{q'})=1$. 
	In particular, for every $1\neq\lambda\in\Irr(V)$ one has $V_\lambda=1$. 
	Moreover, $M/C_M(V)$ is abelian and acts faithfully and irreducibly on $V$, 
	so it is cyclic and acts semiregularly on $V\setminus\{0\}$. 
	It follows that $M_\lambda=C_M(V)$. The result now follows from Proposition~\ref{prop:formula}.
\end{proof}

\begin{lemma}\label{lem:orbit-kernel-indices}
Let a finite abelian group $G$ act on a nontrivial elementary abelian $p$-group $A$, 
and suppose that $A$ is a completely reducible $\F_p[G]$-module. 
Let $V_1,\ldots,V_s$ represent the distinct isomorphism types of irreducible constituents of $A$, 
and put $d_i=\dim_{\F_p}V_i$. Then
\[
\{\vert A:\core_G(\lambda)\vert:1_A\ne\lambda\in\Irr(A)\}=\{p^{\sum_{i\in I} d_i}:
\emptyset\ne I \subseteq \{1,\ldots,s\}\}.
\]
\end{lemma}
\begin{proof}
Let $M=\Irr(A)$, regarded as the dual $\F_p[G]$-module of $A$. Write $M=M_1\oplus\cdots\oplus M_s$, 
where $M_i\cong(V_i^*)^{\oplus n_i}$ and $n_i\geq1$. Since $G$ is abelian,
 the annihilator $\mathfrak m_i$ of $V_i^*$ in $\F_p[G]$ is a maximal ideal, 
 and $E_i=\F_p[G]/\mathfrak m_i$ is a finite field. The simple module $V_i^*$ is one-dimensional over $E_i$, 
 so $\vert E_i\vert=p^{d_i}$. The ideals $\mathfrak m_i$ are distinct because the modules $V_i^*$ are pairwise 
 nonisomorphic. By the Chinese remainder theorem, the image of $\F_p[G]$ on $\operatorname{End}_{\F_p[G]}(M)$ 
 is $E_1\times\cdots\times E_s$,  with each factor acting by scalar multiplication on the corresponding $M_i$.

For $1\neq\lambda=(\lambda_1,\ldots,\lambda_s)$ where $\lambda_i\in M_i$, let $I(\lambda)=\{i:\lambda_i\ne0\}$. 
The coordinate idempotents of this product of fields give
\[
\F_p[G]\lambda=\bigoplus_{i\in I(\lambda)}E_i\lambda_i,
\qquad
\vert \F_p[G]\lambda\vert=p^{\sum_{i\in I(\lambda)}d_i}.
\]
Every nonempty subset $I\subseteq\{1,\ldots,s\}$ occurs as $I(\lambda)$, 
by choosing a nonzero component in each $M_i$ with $i\in I$ and zero components elsewhere. 
Since $|\F_p[G]\lambda|=|\langle \lambda^g : g\in G \rangle|=|A:\core_G(\lambda)|$ for $\lambda\in\Irr(A)$, 
the result follows.

\end{proof}

\begin{cor}\label{lem:homogeneous-orbit-kernels}
Let a finite abelian group $G$ act on a nontrivial elementary abelian $p$-group $A$,
and suppose that $A$ is a completely reducible $\F_p[G]$-module. 
Then the following are equivalent:
\begin{enumerate}[label=(\arabic*)]
\item $A$ is a homogeneous $\F_p[G]$-module.
\item $A/\core_G(\lambda)$ is an irreducible $\F_p[G]$-module for every $1_A\ne\lambda\in\Irr(A)$.
\item $|A:\core_G(\lambda)|$ is independent of the choice of $1_A\ne\lambda\in\Irr(A)$.
\end{enumerate}
\end{cor}
\begin{proof}
Since the dual module of $A/\core_G(\lambda)$ is $\F_p[G]\lambda$, 
the equivalence of (1) and (2) follows from the formula of $\F_p[G]\lambda$ in Lemma~\ref{lem:orbit-kernel-indices}. 
The equivalence of (2) and (3) follows directly from  Lemma~\ref{lem:orbit-kernel-indices}.
\end{proof}

\section{Fitting Height at most 2}\label{sec:height-two}
Throughout this section, $N$ always denotes the nilpotent residual of $G$. 
We first characterize the nilpotent groups 
$G$ with $|\codnl(G)|=2$.
\begin{lemma}\label{nil}
	Let $G$ be a nilpotence group of non-prime-power order. Then $|\codnl(G)|=2$ if and only if
	 $G$ belongs to family~\textup{(\ref{fam:nilpotent})}.
\end{lemma}

\begin{proof}
	Let $G=P_1\times P_2\times\cdots\times P_s$, where $s\geq 2$. Since
$\codnl(G)>0$, we may assume that $P_1$ is nonabelian. By Lemmas~\ref{lem:du} and~\ref{lem:basic},
$\codnl(G)>2$ whenever either $s\geq 3$, or $|\codnl(P_1)|=2$, or there
exists another non-elementary-abelian  $P_k$. Hence none of these cases
occurs, and thus $G$ belongs to family (1). Conversely, assume that
$\codnl(P)=\{p^m\}$. By Lemmas~\ref{lem:du} and~\ref{lem:basic}, $\codnl(G)=\{p^m,qp^m\}$.
\end{proof}
\begin{prop}\label{case}
    Let $G$ be a finite group such that $|\codnl(G)|=2$ and $h(G)=2$. Then the following hold:
	\begin{enumerate}[label=(\arabic*)]
		\item $|\codnl(G/N)| \leq 1$. 
		\item $N$ is a $q$-group for some prime $q$.
		\item If $G/N$ is nonabelian, then $G=N\rtimes P$ where $P\in Syl_p(G)$ for some prime $p\ne q$. Moreover,
		$\cod(G\mid N) = \{b\}$ where $q\mid b$.
		\item If $G/N$ is abelian, then $G'=N$ and $G=Q\rtimes H$ where $Q\in Syl_q(G)$. Moreover, $Q=NC_Q(H)$.
	\end{enumerate}
\end{prop}
\begin{proof}
Let $N/L$ be a chief factor of $G$ and set $\bar G=G/L$. If $\bar N\le\Phi(\bar G)$ or $\bar N\le Z(\bar G)$, 
then $\bar G$ is nilpotent, a contradiction. Hence $\bar N$ is noncentral and has a complement in $\bar G$; 
write $\bar G=\bar N\rtimes\bar M$ where $\bar M\cong G/N$. Let $|\bar N|=q^s$. Lemma~\ref{lem:divide} shows that
$q^s$ divides every element of $\codnl(\bar G\mid\bar N)$.\\

\noindent (1) Assume that $|\codnl(G/N)|=2$. Then $q^d$ divides some element of $\codnl(G/N)$, so $q\mid|G/N|$.
By Lemma~\ref{nil}, $G/N$ is either of prime power order or isomorphic to $P\times E$,
where $P$ is a $p$-group with $\codnl(P)=\{p^m\}$ and $E$ is an elementary abelian $r$-group with $p\neq r$. 
If $G/N$ is of prime power order, then $G/N$ is a $q$-group, which forces $\bar G$ to be a $q$-group, 
a contradiction. So $\bar G$ is of the latter type, and then $\codnl(\bar G)=\codnl(G/N)=\{p^m,qp^m\}$.
If $p=q$, we may assume that $\bar G=(\bar N\rtimes E)\times P$. There is a character in $\Irr_1(\bar N\rtimes E)$
 whose codegree is $q^d$. Then $\{q^d,q^{d+1},q^{d+m}\}\subseteq\codnl(\bar G)$, 
a contradiction. If $q=r$, we may assume that $\bar G=(\bar N\rtimes P)\times E$.
Let $1\neq\lambda\in\Irr(\bar N)$. 
Then $\lambda$ extends to $\mu\in\Irr(\bar N\rtimes P_\lambda)$ such that
\[
\mu^{\bar N\rtimes P}=\theta\in\Irr(\bar N\rtimes P),\qquad \theta(1)=|P:P_\lambda|>1.
\]
Set $\chi=\theta\times 1_E$. Then $\ker\chi=\ker\theta$ does not contain $\bar N$. 
By the first paragraph, $q^d\mid\cod(\chi)$. Hence $\cod(\theta)=\cod(\chi)=qp^m$, 
which implies $q^2p^m\in\codnl(\bar G)$, a contradiction.\\

\noindent (2) Suppose that $s\neq q$ is another prime divisor of $|N|$. Since $N$ is nilpotent, 
there is a normal subgroup $L<N$ of $G$ such that $N/L=N_1/L\times N_2/L$,
where $N_1/L$ and $N_2/L$ are chief factors of $G$ of order a power of $q$ and a power of $s$, 
respectively. 

Let $\bar G=G/L$. If $G/N$ is abelian, then $\bar G'=\bar N$, 
$\bar G/\bar N_1\cong\bar N_2$ and $\bar G/\bar N_2\cong\bar N_1$. 
Corollary~\ref{cor:formula-chief} yields $|N_1|\in\codnl(\bar G/\bar N_2)$ and $|N_2|\in\codnl(\bar G/\bar N_1)$. 
By Lemma~\ref{lem:divide}, 
$\bar G$ has a nonlinear irreducible character whose codegree is divisible by $|\bar N|$. 
This contradicts $|\codnl(G)|=2$.

Now assume that $G/N$ be nonabelian. By~(1), $G/N$ is a $p$-group and  $\codnl(G/N)=\{p^m\}$. Arguing as in~(1), 
we obtain $p\neq q$ and $p\neq s$. Let $\chi\in\Irr(G\mid N)$. Since $N$ is the nilpotent residual and is nilpotent,
 $N$ is a $p'$-group. As $N\nleq\ker\chi$, $N\ker\chi/\ker\chi$ contains a minimal normal subgroup 
 of $G/\ker\chi$. Lemma~\ref{lem:divide} gives $\cod(\chi)\neq p^m$. This means that
\[
\cod\bigl(\bar G/\bar N_1\mid\bar N/\bar N_1\bigr)
=\cod\bigl(\bar G/\bar N_2\mid\bar N/\bar N_2\bigr)=\{\cod(\chi)\}.
\]
Applying Lemma~\ref{lem:divide} again yields $q\mid\cod(\chi)$. On the other hand,  $\cod(\chi)$ divides $|\bar G/\bar N_1|$
which has only the prime divisors $p$ and $s$, a contradiction. We conclude that $N$ is a $q$-group.\\

\noindent (3) If $G/N$ is nonabelian, then by~(1) we have $\codnl(G/N)=\{p^m\}$ for $m \geq 2$.
 By Lemma~\ref{lem:nilone}, $G/N$ is a $p$-group for some prime $p$. By the Schur--Zassenhaus Theorem, 
 $G=N\rtimes P$ where $P \in Syl_p(G)$. Arguing as in~(2) for nonabelian $G/N$, 
 we obtain $\cod(G\mid N)=\{b\}$ with $q\mid b$.\\

\noindent (4) If $G/N$ is abelian, then $G'=N$. Thus $Q\triangleleft G$ for $Q\in Syl_q(G)$. Then $G=Q\rtimes H$ 
 where $H$ is a Hall $q'$-subgroup of $G$. By coprime action,
$Q=[Q,H]\,C_Q(H)\le N\,C_Q(H)$. Therefore $Q=N\,C_Q(H)$.
\end{proof}

We distinguish three cases according to whether $G/N$ and $N$ are abelian.

\subsection{Nonabelian quotient}\label{subsec:nonabelian-quotient}

Throughout this subsection, assume that $G/N$ is nonabelian.

Checking the three classes of groups in Isaacs--Passman 
\cite[Theorem~II]{isaacsHalfTransitiveAutomorphism1966} with GAP yields the following result.
\begin{cor}\label{cor:half}
Suppose that a finite $p$-group $P$ of nilpotency class $2$ acts faithfully on a finite group $A$. 
If $P$ acts half-transitively and non-semiregularly on $A^{\#}$, then $A\rtimes P$ belongs to family~\textup{(\ref{fam:half-transitive})}.
\end{cor}
	
\begin{thm}\label{thm:case1}
The equality $\vert\codnl(G)\vert=2$ holds if and only if $G$ belongs to family~\textup{(\ref{fam:quaternion})} 
or~\textup{(\ref{fam:half-transitive})}.
\end{thm}
\begin{proof}
Proposition~\ref{case} (2) yields $G=N\rtimes P$ with $P\in\mathrm{Syl}_p(G)$, and $|\cod(G\mid N)|=|\codnl(P)|=1$.
We  show that $|\cod(G)|=4$. Proposition \ref{case} (3) gives that
\[|\cod(G)|=|\cod(G\mid N)|+|\cod(P)|.\]
 By Lemma \ref{lem:du}, it suffices to prove that $P/P'$ is elementary abelian.

Let $V$ be a top $G$-chief factor of $N$ and $1\neq \lambda \in \Irr(V)$. Write $F=V\rtimes P$ and $C=C_P(V)$.
Proposition~\ref{case} gives $\cod(F\mid V) = \{b\}$. Let $1\neq \lambda \in \Irr(V)$ and extend $\lambda$
 to $F_\lambda=V\rtimes P_\lambda$ by $\widehat\lambda(vx)=\lambda(v)$ for $v\in V$, $x\in P_\lambda$.
Let $\beta\in\Irr(F_\lambda/V)$ and $\chi=(\widehat\lambda\beta)^F\in\Irr(F)$; write $K=\ker(\chi)$.

We first prove $K\le C$. Since $V$ is a chief factor of $G$ and $\lambda\ne1$, the proper subgroup 
$\core_P(\ker\lambda)=\bigcap_{x\in P}(\ker\lambda)^x$ of $V$ is $G$-invariant and hence trivial; 
thus $K\cap V=\ker(\chi|_V)=1$. As $K,V\trianglelefteq F$, this gives $[K,V]\le K\cap V=1$,
so $K\le C_F(V)=V\times C$. Now $KC\cap V\trianglelefteq F$ and $V$ is a minimal normal subgroup of $F$;
if $KC\cap V=V$, then $V\le KC$, whence $VK/K\le KC/K\cong C/(C\cap K)$ is a $p$-group, 
while $VK/K\cong V/(V\cap K)\cong V$ is a $q$-group, forcing $V\le K$, a contradiction.
Hence $KC\cap V=1$ and $K\le C$.
Then
\[ K=K\cap C=\bigcap_{x\in W}(\ker(\chi_C))^x=\bigcap_{x\in P}(\ker(\beta_C))^x=\core_P(\ker(\beta_C))
\] and
\[
\cod(\chi)=\frac{|V|\,|P_\lambda|}{\beta(1)\,|\core_P(\ker(\beta_C))|}.
\]
Taking $\beta=1$ gives $\core_P(P_\lambda)=C$, and hence $b=\cod(\chi)=|V|\,|P_\lambda:C|$. 
Thus $|P_\lambda|=b|C|/|V|$ is independent of the choice of $\lambda$. 
It follows that $P$ acts half-transitively on $\Irr(V)^{\#}$.	
By the \cite[Theorem II]{isaacsHalfTransitiveAutomorphism1966}, $|P_\lambda|\leq 2$.
If $|P_\lambda|=1$, then $F$ is a Frobenius group with kernel $V$ and complement $P$.
Thus $P\cong Q_8$. Suppose that $|P_\lambda|=2$.
By the Corollary \ref{cor:half}, $P\cong D_8$, $SmallGroup(16,13)$ or $2^{1+4}_-$. 
In all cases, $P/P'$ is an elementary abelian group.

Hence $G$ is one of the groups in \cite[Theorem A]{zengFiniteGroupsNonprimepower2025} (2a) or (4), that is family~\textup{(\ref{fam:quaternion})} 
or~\textup{(\ref{fam:half-transitive})} in Theorem~\ref{thm:classification}. Conversely, 
All of these groups satisfy $|\codnl(G)|=2$.
\end{proof}

\subsection{Abelian residual and quotient}\label{subsec:abelian-residual}

Throughout this subsection, assume that both $N$ and $G/N$ are abelian.

\begin{thm}\label{thm:case2}
The equality $\vert\codnl(G)\vert=2$ holds if and only if $G$ belongs to one of the families~\textup{(\ref{fam:abelian-centralizer})--(\ref{fam:abelian-frobenius})}.
\end{thm}
\begin{proof}
By the Proposition \ref{case} (4), $G'=N$ and $G=Q\rtimes H$ where $Q\in Syl_q(G)$. Moreover, $Q=NC_Q(H)$.
By the coprime action of $H$ on the abelian group $N$, $N=[N,H]\times C_N(H)$.
Since
\[
G/[N,H]=N/[N,H]\times H[N,H]/[N,H],
\]
where $N/[N,H]$ is a $q$-group and $H[N,H]/[N,H]\cong G/Q$ is nilpotent, $G/[N,H]$ is nilpotent.
Hence $C_N(H)=1$, which means that $C_Q(H)\cap N=1$. Let $R=C_Q(H)\times H$. Then $G=N\rtimes R$.
We consider two cases according to whether $C_R(V)$ is trivial for every top $G$-chief factor $V$ of $N$.\\

\noindent Case 1: There exists a top $G$-chief factor $V$ of $N$ such that $C_R(V)\neq 1$.\\
Write $|V|=q^d$. Corollary~\ref{cor:formula-chief} yields $\codnl(G)=\{q^d,q^dr\}$, 
where $r$ is a prime, and $C_R(V)$ is an elementary abelian $r$-group. 
Let $W$ be another top $G$-chief factor of $N$. Applying Corollary~\ref{cor:formula-chief} again, 
we get $|W|\in\codnl(G)=\{q^d,q^dr\}$. If $|W|=q^dr$, 
then $r=q$ and $C_R(W)=1$. In this case $C_R(V)$ is a $q$-group (also by Corollary~\ref{cor:formula-chief}). 
Thus $C_R(V)\leq C_Q(H)\leq C_R(W)$, a contradiction. Hence all $G$-chief factors of $N$ have order $q^d$.

If every $N/\core_R(\lambda)$ is a $G$-chief factor, then $N$ is isomorphic to a subgroup of the direct product of 
the quotients $N/\core_R(\lambda)$, which is elementary abelian. Hence $N$ is elementary abelian.
Set $Z_0=C_Q(H)$. Since $Z_0$ is a $q$-group, we have $C_{N/\core_R(\lambda)}(Z_0)\neq 0$. Since $C_{N/\core_R(\lambda)}(Z_0)$ is $R$-invariant,
we have $N/\core_R(\lambda)=C_{N/\core_R(\lambda)}(Z_0)$. Therefore $[N,Z_0]\leq\bigcap \core_R(\lambda)=1$. Consequently 
the $q$-part of $R$ acts trivially on $N$; by Maschke's theorem we obtain that $N$ is a completely reducible 
$\F_q[R]$-module. Since $N/\core_R(\lambda)$ is an irreducible $\F_q[R]$-module for every
$1_N\ne\lambda\in\Irr(N)$, Lemma~\ref{lem:homogeneous-orbit-kernels} implies that
$N$ is a homogeneous $\F_q[R]$-module.
Thus we have $C=C_R(N)=C_R(V)$. Now $R/C$ is cyclic and acts fixed-point-freely on $N$; that is, $G$ belongs to family~\textup{(\ref{fam:abelian-centralizer})}.

If there exists $\lambda\in\Irr(N)$ such that $N/\core_R(\lambda)$ is not a chief factor,
then $|N:\core_R(\lambda)|\geq q^{d+1}$. Corollary~\ref{cor:formula-chief} gives $q^{d+1}=q^dr$. Hence $q=r$, $|N:\core_R(\lambda)|=q^{d+1}$, 
and $R_\lambda=C_R(N/\core_R(\lambda))=1$. Now $R$ acts faithfully on $N/\core_R(\lambda)$. Since in this case $C_R(V)$ 
is an elementary abelian $q$-group, we have $Z_0\geq C_R(V)>1$. If $N/\core_R(\lambda)$ is elementary abelian, 
put $W=N/\core_R(\lambda)$. Then there exists $U\leq W$ such that $W/U$ is an irreducible $\F_q[R]$-module and $|W/U|=q^d$.
Moreover, by Maschke's theorem $W$ is a completely reducible $\F_q[H]$-module, so there exists an irreducible
$\F_q[H]$-submodule $L$ such that $W=L\oplus U$. Now $Z_0$ acts trivially on $W/U$. Hence $Z_0>1$ yields a 
nontrivial element of $\operatorname{Hom}_{\F_q[H]}(L,U)$; by Schur's lemma we obtain $d=1$. If $\exp(N/\core_R(\lambda))=q^2$,
let $\Omega_1(N/\core_R(\lambda))=E/\core_R(\lambda)$. Then $N/E$ is a top chief factor of order $q$, so $d=1$. 
In conclusion, $d=1$ and $C_H(V)=1$ for every top chief factor $V$ (with $r=q$). 
Therefore $H$ is cyclic and $|H|\mid q-1$. Hence $G$ belongs to family~\textup{(\ref{fam:abelian-noncoprime})}.\\

\noindent Case 2. Every top $G$-chief factor $V$ of $N$ satisfies $C_R(V)=1$.\\
Then the abelian group $R$ has a faithful irreducible $\F_q[R]$-module. Hence $R$ is cyclic, 
and $q$ has order $d$ modulo $|R|$. Moreover, $Z_0\leq C_R(V)=1$. 
Thus $R=H$ acts fixed-point-freely on $N/\Phi(N)$. By Lemma~\ref{lem:frob}(1),
 $G$ is a Frobenius group, and by Proposition \ref{prop:formula},
\[
\codnl(G)=\bigl\{|N:\core_R(\lambda)|: 1\neq\lambda\in\Irr(N)\bigr\}.
\]
If $N$ is elementary abelian, then $G$ belongs to family~\textup{(\ref{fam:abelian-frobenius-elementary})} 
by Lemma~\ref{lem:orbit-kernel-indices}. 
If $N$ is not elementary abelian, we may assume that $N=A_1\times A_2\times\cdots\times A_s$ 
where each $A_i$ is $H$-indecomposable for $1\leq i\leq s$, and $\exp(A_1)=q^k\geq q^2$. 
By \cite[Corollary 1(d)]{H77}, the $H$-chief factors of each $A_i$ are all isomorphic. 
Put $B=A_2\times\cdots\times A_s$. Lemma~\ref{lem:frob}(4) yields
\[
|\codnl(G)|\geq|\codnl(G/B)|\geq k\geq 2.
\]
Therefore $\exp(A_1)=q^2$. Since the top $G$-chief factors of $N$ have order $q^d$, 
we have $|A_1|=q^{2d}$ and $\Omega_1(A_1)$ is an irreducible $\F_q[H]$-module of dimension $d$.
Suppose that the $G$-chief factors in $A_2$ are not isomorphic to $\Omega_1(A_1)$, 
and let $L$ be a top $G$-chief factor of $A_2$. We know that some quotient of $G$ is 
isomorphic to $D=(A_1\times L)\rtimes H$. Choose $\alpha\in\Irr(A_1)$ of 
order $q^2$ and $1\neq\beta\in\Irr(L)$, and put $\lambda=\alpha\times\beta$.
Since $\Omega_1(A_1)$ and $L$ are non-isomorphic indecomposable $H$-subgroups, 
the only nontrivial indecomposable $H$-invariant subgroups of $A_1\times L$ are $A_1$ and $L$.
Moreover, since $\Omega_1(A_1)\nsubseteq\ker\alpha$ and $L\nsubseteq\ker\beta$, 
$\ker\lambda$ contains no $H$-invariant subgroup. Thus $(A_1\times L)_\lambda=1$.
We know that $D$ is also a Frobenius group. Therefore
\[
|A_1\times L|=q^{3d}\in\codnl(D)\subseteq\codnl(G),
\]
a contradiction. Hence all $G$-chief factors of $N$ are isomorphic; that is, $G$ belongs to family~\textup{(\ref{fam:abelian-frobenius-exponent})}.

If $G$ belongs to family~\textup{(\ref{fam:abelian-centralizer})}, then $R_\lambda=C_R(V)$ for every $1\neq\lambda\in\Irr(N)$ 
(Since $R/C_R(V)$ acts fixed-point-freely on $N$). By the Proposition \ref{prop:formula}, $R_\lambda\ge C_R(N/\core_R(\lambda))$. Hence $R_\lambda=C_R(V)=C_R(N/\core_R(\lambda))$
for every $1\neq\lambda\in\Irr(N)$. Since $N$ is homogeneous, Lemma~\ref{lem:homogeneous-orbit-kernels} 
yields that $|N:\core_R(\lambda)|=q^d$ does not depend on the choice of $\lambda$. 
Moreover, as $C_R(V)$ is elementary abelian $r$-group, the formula of the Proposition \ref{prop:formula}
gives $\codnl(G)=\{q^d,q^dr\}$. If $G$ belongs to family~\textup{(\ref{fam:abelian-noncoprime})}, then
\[
\{|N:\core_R(\lambda)|:1\neq\lambda\in\Irr(N)\}=\{q,q^{2}\}.
\]
If $|N:\core_R(\lambda)|=q$, then $N/\core_R(\lambda)$ is a chief factor of $G$. 
Hence, by Proposition~\ref{prop:formula} and the fact that $H$ acts faithfully on $N/\core_R(\lambda)$,
$R_{\lambda}=C_R(N/\core_R(\lambda))=Z_0$ which is an elementary abelian $r$-group. 
If $|N:\core_R(\lambda)|=q^{2}$, then $R_\lambda=C_R(N/\core_R(\lambda))=1$. Therefore, 
by the formula of the Proposition \ref{prop:formula},
$\codnl(G)=\{q,q^{2}\}$. If $G$ belongs to family~\textup{(\ref{fam:abelian-frobenius-elementary})}, then the irreducible $\F_q[H]$-submodules of $N$ have dimension 
$d=\mathrm{ord}_H(q)$. Since $H$ acts fixed-point-freely on $N$, we have
$C_H(N/\core_H(\lambda))=1$ for every $1\neq\lambda\in\Irr(N)$.
Lemma~\ref{lem:orbit-kernel-indices} and Proposition~\ref{prop:formula} give
\[
\codnl(G)=\{|N:\core_H(\lambda)|:1\neq \lambda\in\Irr(N)\}=\{q^d,q^{2d}\}.
\]
For $G$ in family~\textup{(\ref{fam:abelian-frobenius-exponent})}, the result is immediate from Lemma~\ref{lem:frob}(3).
\end{proof}

\subsection{Nonabelian residual and abelian quotient}\label{subsec:nonabelian-residual}

Throughout this subsection, assume that $N$ is nonabelian and $G/N$ is abelian. In this case, $N=G'$, 
a fact we shall use without further comment.

\begin{lemma}\label{case2Nabelian2}
Assume that $\vert\codnl(G)\vert=2$.
Then $N\in\mathrm{Syl}_q(G)$ and $G=N\rtimes H$, where $H$ is cyclic Hall-$q'$ subgroup of $G$ and 
acts fixed-point-freely on $N/N'$. If $|\codnl(G/N')|=2$, then $H$ acts fixed-point-freely on $N$.
\end{lemma}
\begin{proof}
By Proposition \ref{case}, $G=Q\rtimes H$, where $Q\in Syl_q(G)$. Let $\bar G=G/N'$. 
Then the nilpotence residual of $\bar G$ is $\bar N=\bar G'$. If $|\codnl(\bar G)|=1$, 
Lemma~\ref{cod1} gives  that $N=Q$ and cyclic $H$ acts fixed-point-freely on $N/N'$. 
If $|\codnl(\bar G)|=2$, then Theorem \ref{thm:case2} applies. 
If $\bar G$ belongs to family~\textup{(\ref{fam:abelian-frobenius})}, 
then again $Q=N$ and the cyclic group $H$ acts 
fixed-point-freely on $N/N'$. In this case the two nonlinear codegrees 
are both powers of $q$. Lemma~\ref{lem:sylow} shows that every Sylow subgroup of $H$ acts 
fixed-point-freely on $N$, and hence $H$ acts fixed-point-freely on $N$.
 Next we eliminate families~\textup{(\ref{fam:abelian-centralizer})} 
and~\textup{(\ref{fam:abelian-noncoprime})} in turn.

Suppose that $\bar G$ belongs to family~\textup{(\ref{fam:abelian-centralizer})} and $r\neq q$.
Now $Q=N$, $C=C_H(N/N')$ is a nontrivial elementary abelian $r$-group, 
and $H/C$ is cyclic and acts fixed-point-freely on $N/N'$. Therefore $H/C$ acts fixed-point-freely on $N$ by
Lemma~\ref{lem:frob} $(1)$. Consequently $C=C_H(N)$ and $C\leq Z(G)$. Let $1\neq\theta\in\Irr(N)$.
By \cite[Corollary 6.28]{isaacsCharacterTheoryFinite1976}, there exists an extension $\hat\theta$ of $\theta$ 
to $N\rtimes H_{\theta}$ such that $C\leq\ker(\hat\theta)$. In fact, if $\hat\theta_C=\theta(1)\lambda$
where $\lambda\neq 1_C$, let $\mu$ be an extension of $\lambda$ to $H_\theta$.
Then $\hat\theta_0(1_N\times\mu^{-1})$ is an extension of $\theta$ and $C\leq\ker(\hat\theta)$.
By Gallagher's theorem, $(\hat\theta\beta)^G\in \Irr(G)$ for $\beta\in\Irr(H_\theta N/N)$.
Since $H/C$ acts fixed-point-freely on $N/N'$ and 
$N_\theta\neq N$, we have $\ker(\chi)=N_\theta\times\ker(\beta_C)$. 
Therefore
\[
\cod((\hat\theta\beta)^G)=\frac{|G:\ker(\chi)|}{\chi(1)}=\frac{|N:N_\theta|}{\theta(1)}\cdot|H_\theta:C||C:\ker(\beta_C)|.
\]
By the arbitrariness of $\beta$, and since $C$ is an elementary abelian $r$-group, 
$|C:\ker(\beta_C)|$ can take the values $1$ and $r$. Since $\codnl(G)=\{q^d,rq^d\}$, we have
\[
\frac{|N:N_\theta|}{\theta(1)}\,|H_\theta:C|=q^d.
\]
Let $\psi\in\Irr(G/C)$ be nonlinear. Since $NC/C=(G/C)'$, let $\theta$ be an irreducible 
constituent of $\psi_N$. By the above discussion, there exist an extension $\hat\theta$ of $\theta$ 
to $N$ and $\beta\in\Irr(H_\theta N/N)$ such that $\psi=(\hat\theta\beta)^G$. Since $C\leq\ker(\psi)$, 
we have $\beta_C=1$. Therefore $\cod(\psi)=q^d$. Thus $|\codnl(G/C)|=1$. By Lemma~\ref{cod1},
$(G/C)'=NC/C$ is abelian, a contradiction.

Suppose that $\bar G$ belongs to family~\textup{(\ref{fam:abelian-centralizer})} with $r=q$, or to family~\textup{(\ref{fam:abelian-noncoprime})}.
In both cases $H$ is cyclic and every codegrees in $\codnl(G)$ is a power of $q$. By Lemma \ref{lem:sylow}, 
$H$ acts fixed-point-freely on $N$. We prove that $\codnl(G)=\{q,q^2\}$. 
This already holds in family~\textup{(\ref{fam:abelian-noncoprime})}. We now assume that $\bar G$ belongs to family~\textup{(\ref{fam:abelian-centralizer})} and $r=q$.
Then $\codnl(G)=\{q^d,q^{d+1}\}$, where $d=\operatorname{ord}_{|H|}(q)$ and 
every $H$-chief factor has order $q^d$. Let $\chi\in\Irr(G\mid N')$ and write $K=\ker(\chi)$. 
Let $\theta$ be an irreducible constituent of $\chi_N$. 
By Clifford's theorem, $\chi(1)=e\,|I_G(\theta):N|\,\theta(1)$.
On the other hand, $K\cap N\leq\ker(\theta)$. For $k\in K$ and $n\in N$, 
there exists $m\in\ker(\theta)$ such that $knk^{-1}=mn$. Hence
\[
\theta^k(n)=\theta(knk^{-1})=\theta(mn)=\theta(n).
\]
By the arbitrariness of $k$ and $n$, we have $K\leq I_G(\theta)$. Moreover, since $N/N\cap K$ is nonabelian,
 $|N:N\cap K|\geq q^{2d}$ and $|Z(N/N\cap K)|\geq q^d$. Therefore
\[
\begin{aligned}
\cod(\chi)
&=\frac{|G:K|}{\chi(1)}
=\frac{|NK:K|}{\theta(1)}\cdot\frac{|I_G(\theta):NK|}{e}\\[2pt]
&\geq\frac{|N:N\cap K|}{\theta(1)}
\geq\bigl(|N:N\cap K|\,|Z(N/N\cap K)|\bigr)^{1/2}\geq q^{3d/2}.
\end{aligned}
\]
Since $\cod(\chi)\leq q^{d+1}$, we obtain $d\leq 2$. If $d=2$, the above inequality forces $|N:N\cap K|=q^4$
and $|Z(N/N\cap K)|=q^2$. Hence $|(N/N\cap K)'|=q$, contradicting the fact that every $H$-chief factor of $N$
has order $q^d$. Therefore $d=1$. Hence, by Lemma \ref{lem:basic}(3) and Lemma \ref{lem:nilone}(2), $\codnl(Q)=\{q^2\}$. 
Then Lemma~\ref{lem:p-group-one-codegree} gives $c(Q)=2$.
Let $\varphi\in\Irr(Q)$ be nonlinear. Since $Q'\leq G'=N$, the group $H$ acts fixed-point-freely on $Q'$.
 Hence $H_\varphi=1$. This means that $\varphi^G\in\Irr(G)$, and
\[
\begin{aligned}
\cod(\varphi^G)
&=\frac{|G:\ker(\varphi^G)|}{\varphi^G(1)}\\[2pt]
&=\frac{|N:\ker(\varphi)|}{\varphi(1)}
\,|\ker(\varphi):\core_H(\varphi)|\\[2pt]
&=q^2\,|\ker(\varphi):\core_H(\varphi)|.
\end{aligned}
\]
Hence $|\ker(\varphi):\core_H(\varphi)|=1$. This means that $\ker(\varphi)$ is 
$H$-invariant. If $\varphi\in\Irr(Q\mid N')$, then $Q/\ker(\varphi)$ is nonabelian. 
Since $|Q/\ker(\varphi)|<\cod(\varphi)^2=q^4$, we obtain $|Q/\ker(\varphi)|=q^3$. 
Moreover, since $N\ker(\varphi)/\ker(\varphi)$ is nonabelian, 
we have $Q/\ker(\varphi)=N\ker(\varphi)/\ker(\varphi)$. Note that $\ker(\varphi)$ is $H$-invariant 
and $H$ acts fixed-point-freely on $N$; thus $H$ acts fixed-point-freely on $Q/\ker(\varphi)$. 
This implies that $C_Q(H)\leq\ker(\varphi)$. By the \cite[Lemma 2.1]{burkettPartialGVZGroups2021},
\[
 \bigcap_{\varphi\in\Irr(Q\mid N')}\ker(\varphi)=1. 
\]
Therefore $C_Q(H)=1$. Recall that $Q=C_Q(H)N$. Hence $Q=N$. However, in both of the cases under consideration 
we have $Q>N$, a contradiction. 
\end{proof}

\begin{thm}\label{thm:case3}
Assume that $G$ is a Frobenius group with kernel $N$. Then $|\codnl(G)|=2$ if and only if $G$ belongs to family~\textup{(\ref{fam:nonabelian-frobenius})}.
\end{thm}
\begin{proof}
	Since $G$ is a Frobenius group with kernel $N$, we have
\[
\codnl(G)
=
\left\{
\frac{|N:\ker(\theta^G)|}{\theta(1)}
:
1\neq\theta\in\Irr(N)
\right\}.
\]
Lemma~\ref{lem:frob}(2) shows that every $G$-chief factor of $N$ has order $q^d$ where $d=\Ord_q(|H|)$.

Suppose first that $|\codnl(G/N')|=1$. Then Lemma~\ref{cod1} gives that $\codnl(G/N')=\{q^d\}$ 
and $N/N'$ is a homogeneous $\F_q[H]$-module. Let $\theta\in\Irr_1(N)$, 
and put $\bar{G}=G/\ker(\theta^G)$. Both $\bar{N}'$ and $\bar{N}/\bar{N}'$ have order at least $p^d$. By
Lemma \ref{lem:basic} (2),
\[
\cod(\theta^G)^2
>
|\bar{G}|
>
|\bar{N}|
\ge p^{2d}.
\]
Consequently, $\cod(\theta^G)=p^k>p^d$, as required in family~\textup{(\ref{fam:nonabelian-frobenius-homogeneous})}
and in this case $\codnl(G)=\{q^d,q^k\}$ for some $k>d$.

Now suppose that $|\codnl(G/N')|=2$. By Theorem~\ref{thm:case2}, $G/N'$ belongs to family~\textup{(\ref{fam:abelian-frobenius})}. In this case, $\codnl(G)=\{q^d,q^{2d}\}$.
We claim that $c(N)=2$. Otherwise, choose $\chi\in\Irr(G\mid\gamma_3(N))$. Since $\ker(\chi)\le N$, 
we may assume that $\chi$ is faithful. Then $|N|<|G|<\cod(\chi)^2\le p^{4d}$. As each of $N/N'$, $N'/\gamma_3(N)$,
and $\gamma_3(N)$ has order at least $q^d$, it follows that $|N|=q^{3d}$. 
Let $\eta\in\Irr(G/\gamma_3(N))$ be nonlinear. Then $\ker(\eta)^G=\gamma_3(N)$, and
$q\le\eta(1)=|N/\gamma_3(N):Z(\eta)/\gamma_3(N)|\le q^{d/2}$.
Thus
\[
q^d
<
\cod(\eta^G)
=
\frac{|N:\ker(\eta)^G|}{\eta(1)}
<
q^{2d},
\]
a contradiction. The claim follows.

Let $\theta\in\Irr(N)$ be nonlinear, and put $\bar{N}=N/\ker(\theta)^G$. 
Then $|\bar{N}|=q^{2d}$ or $q^{3d}$. If $|\bar{N}|=q^{2d}$, then $|Z(\bar{N})|=q^d$, so
$q^{3d/2}\le\cod(\theta^G)<q^{2d}$, again a contradiction. Hence $|\bar{N}|=q^{3d}$. In this case,
$\theta(1)\le |\bar{N}:Z(\bar{N})|^{1/2}\le q^d$.
It follows that $\cod(\theta^G)=q^{2d}$, $\theta(1)=q^d$, and $|Z(\bar{N})|=q^d$. 
Therefore $\bar{N}'=Z(\bar{N})$ is a $G$-chief factor of $\bar{N}$. 
For every nonlinear $\varphi\in\Irr(\bar{N})$, we have $\ker(\varphi)^G=1$, and hence
\[
\varphi(1)
=
\frac{|\bar{N}|}{\cod(\varphi^G)}
=
q^d.
\]
The \cite[Lemma 2.1]{zengFiniteGroupsNonprimepower2025} shows that $\bar{N}$ is ultraspecial, giving family~\textup{(\ref{fam:nonabelian-frobenius-ultraspecial})}.

Conversely, the conclusion follows directly from the definitions of the two classes of groups.
\end{proof}

\begin{prop}\label{prop:codchi}
	Let $G=N\rtimes H$ be a finite group, where cyclic group $H$ act fixed-point-freely on $N/N'$. Let $1\neq\theta \in \Irr(N)$
	and $\chi\in\Irr(G\mid\theta)$. Then
	\[ \cod(\chi)=f_H(\theta)\,|H_\theta|.
	\]
\end{prop}
\begin{proof}
Since $H$ acts fixed-point-freely on $N/N'$, we have $[H,N]=N$, and hence $G'=N$. 
Let $1\neq\theta\in\Irr(N)$. As $H$ is cyclic, $\theta$ extends to $N\rtimes H_\theta$. 
Let $\chi\in\Irr(G\mid\theta)$ and put $K=\ker\chi$. Then $K\cap N=\core_H(\theta)$, so
$[K,N]\le K\cap N=\core_H(\theta)$. Since $H$ acts fixed-point-freely on the nontrivial quotient $N/N'\core_H(\theta)$, 
it follows that $K\le N$, and therefore $K=\core_H(\theta)$. Consequently, $\cod(\chi)=f_H(\theta)\,|H_\theta|$.
\end{proof}
\begin{lemma}\label{specialN}
	Assume that $G$ is not a Frobenius group with kernel $N$. If $|\codnl(G)|=2$, then the following hold:
    \begin{enumerate}[label=(\arabic*)]
    \item Let $1\neq\theta\in\Irr(N)$ and $\chi\in\Irr(G\mid\theta)$. Then $H_\theta\in \{1,C_H(N')\}$ where $C_H(N')>1$ and both values are possible.
	 If $|H_\theta|=1$, then $f_H(\theta)=q^d$ and  $\cod(\chi)=q^d$.
	 If $H_\theta=C_H(N')$, then $|f_H(\theta)|=q^k$  and $\cod(\chi)=q^k|C_H(N')|$  where 
	 $k$ is independent of choice of $\theta$.

	\item $N$ is a special $q$-group and $H/S$ act fixed-point-freely on elementary abelian group $N'$.
	\end{enumerate}
\end{lemma}
\begin{proof}
 By Lemma~\ref{case2Nabelian2}, we have $|\codnl(G/N')|=1$. Lemma~\ref{cod1} then gives $N/N'$ is a 
 homogeneous $\F_q[H]$-module and $\codnl(G/N')=\{q^d\}$ where $d=\ord_H(q)$. 
 
\noindent (1) If $\theta$ is linear, then $|H_\theta|=1$. Lemma~\ref{lem:homogeneous-orbit-kernels} gives
$f(\theta)=|N:\core_H(\theta)|=q^d$ where $d=\ord_H(q)$. Thus $\cod(\theta^G)=f(\theta)|H_\theta|=q^d$.
Assume that $\codnl(G)=\{q^d,b\}$. By Lemma~\ref{lem:sylow} we may assume that $b=sq^k$, 
with $s>1$ and $(s,q)=1$. Thus Proposition~\ref{prop:codchi} yields $|H_\theta|=1$ or $s$. Since $H$ is cyclic,
every stabilizer of order $s$ is the unique subgroup  $S$ of order $s$ in $H$. In the proof of part (2), 
we will show that $S=C_H(N')$. 
If $|H_\theta|=1$, by Proposition~\ref{prop:codchi}
we have $\cod(\chi)=f(\theta)=q^d$.\\

\noindent (2) We first show that $c(N)=2$. Let $L/E$ be a chief factor of $G$ with $E<L\le N'$.
We know that $C_{L/E}(N)$ is nontrivial and $G$-invariant. Hence $L/E\le Z(N/E)$.  
Let $1\neq\lambda\in\Irr(L/E)$. Then $H_\lambda=C_H(L/E)$. Write $T=C_H(L/E)$.
 By the \cite[Corollary 13.30]{isaacsCharacterTheoryFinite1976}, 
there exists a $T$-invariant $\theta\in\Irr(N/V\mid\lambda)$. Since $L\le N'$, 
the character $\theta$ is nonlinear. As $L/E\le Z(N/E)$, we have $H_\theta\le H_\lambda=T$,
so $H_\theta=T$ and thus $T=1$ or $S$.

Suppose that $T=1$. Then $H$ acts fixed-point-freely on $L/E$, and $|L/E|=q^d$ 
where $d=\ord_{|H|}(q)$. Set $D=\core_H(\theta)$ and $Q=N/D$. Then $D\cap L=E$. Since $L\leq N'$, 
$|Q'|\geq|LD:L|=|L:E|=q^d$. Since $Q/Q'$ is a nontrivial quotient of $N/N'$, $|Q:Q'|\geq q^d$. 
It follows that $|Q|=\geq q^{2d}$. Hence
\[ q^d=f_H(\theta)=\frac{|Q|}{\theta(1)}>\sqrt{|Q|}\geq q^d,
\]
a contradiction. Therefore $C_H(L/E)=T=S$. Since $L/E$ was an arbitrary $G$-chief factor of $N'$, we conclude that $[N',S]=1$. 
As $S$ acts fixed-point-freely on $N/N'$, we have $[N,S]=N$. By the three-subgroups Lemma,
 $[N,N']=[[N,S],N']=1$. Therefore, $c(N)=2$.

 We next prove that $Z(N)=N'$. Set $Z=Z(N)$. Since $S$ acts coprimely on $Z$, we have
\[
Z=C_Z(S)\times[Z,S].
\]
As $c(N)=2$ and $N/N'$ is elementary abelian, $N'$ is elementary abelian.
Note that $H/S$ acts fixed-point-freely on every chief factor of $N'$; 
hence $H/S$ acts fixed-point-freely on $N'$, and $C_H(N')=S$. This implies $N'\le C_Z(S)$. 
On the other hand, the fixed-point-free action of $S$ on $N/N'$ shows that $C_Z(S)\le C_N(S)\le N'$.
Hence $N'=C_Z(S)$.

Let $A=[Z,S]$. It remains to show that $A=1$. Suppose that $A\neq1$. By complete reducibility of $A$,
we may choose an $H$-invariant complement $B/N'$ to $AN'/N'$ in $N/N'$. Then $N=A\times B$ and $B'=N'$.
Let $\theta\in\Irr(N)$ be nonlinear with $H_\theta=S$. Since $S$ acts fixed-point-freely on $A$,
we may write $\theta=1_A\times\beta$, where $\beta\in\Irr(B)$ is nonlinear and $H_\beta=S$. 
Let $1_A\neq\alpha\in\Irr(A)$, and set
\[
A_\alpha=\bigcap_{h\in H}\ker(\alpha)^h,
\qquad
B_\beta=\bigcap_{h\in H}\ker(\beta)^h.
\]
Since $A$ is $\F_q[H]$-isomorphic to $AN'/N'$, the group $H$ acts fixed-point-freely on $A$ and $A$ is homogeneous.
 By Theorem~2.13 of [1], $|A:A_\alpha|=q^d$. We claim that
\[
N_{\alpha\times\beta}=A_\alpha\times B_\beta.
\]
Indeed, let $(a,b)\in N_{\alpha\times\beta}$. Then $\alpha^h(a)\beta^h(b)=\beta(1)$ for all $h\in H$.
Recall that $\beta$ is $S$-invariant. Thus, for $s\in S$ and $h\in H$, we have $\beta^{hs}=\beta^{h}$,
and hence
\[
\alpha^{hs}(a)\beta^{h}(b)=\beta(1)=\alpha^{h}(a)\beta^{h}(b),
\]
which gives $\alpha^{hs}(a)=\alpha^{h}(a)$. Therefore $S$ fixes $aA_\alpha$. 
Since $C_{A/A_\alpha}(S)=C_A(S)A_\alpha/A_\alpha=1$, we conclude that $a\in A_\alpha$, 
and then $\beta^h(b)=\beta(1)$ for all $h\in H$, so that $b\in B_\beta$. The reverse inclusion is obvious, 
and the claim follows. Consequently,
\[
f_H(\alpha\times\beta)=\frac{|N:N_{\alpha\times\beta}|}{\beta(1)}
=|A:A_\alpha|\,f_H(\beta)>q^d.
\]
On the other hand, $H_{\alpha\times\beta}=H_\alpha\cap H_\beta=1$, so that $f_H(\alpha\times\beta)=q^d$ by~(1),
a contradiction. Hence $A=1$, that is, $Z(N)=N'$.
\end{proof}

\begin{cor}\label{cor:special}
	Assume that $G$ is not Frobenius with kernel $N$ and $|\codnl(G)|=2$. 
	Let $K< N'$ be G-invariant, then $N/K$ is a special $q$-group.
\end{cor}
\begin{proof}
By Lemma \ref{case2Nabelian2}, $C_H(N')>1$. Thus $G/K$ is not Frobenius with kernel $N/K=G'/K$ 
which is also the nilpotent residual of $G/K$. If $|\codnl(G/K)|=1$, then Lemma \ref{cod1} yields that
 Thus $|\codnl(G/K)|=2$. Applying Lemma \ref{specialN} to $G/K$, we obtain that $N/K$ is a special $q$-group.
\end{proof}
\begin{lemma}\label{oneS}
Let $G=N\rtimes H$, where $N$ is a special $q$-group for a prime $q$ and $H$ is a cyclic $q'$-group. 
Assume that $C_H(N')>1$, that $H$ acts fixed-point-freely on $N/N'$, and that $H/C_H(N')$ acts fixed-point-freely on $N'$. 
Let $1\neq\lambda\in\Irr(N')$ and set $Z_\lambda/\ker(\lambda)=Z(N/\ker(\lambda))$.
Then the following hold.
\begin{enumerate}[label=(\arabic*)]
  \item $|\Irr(N\mid\lambda)|=|Z_\lambda:N'|$. There is exactly one
  $\theta_0\in\Irr(N\mid\lambda)$ with $H_{\theta_0}=C_H(N')$, and
  $H_\theta=1$ for every other $\theta\in\Irr(N\mid\lambda)$.
  \item If $Z(N/\core_H(\lambda))=N'/\core_H(\lambda)$, then for all $\theta\in\Irr(N\mid\lambda)$, $\core_H(\theta)=\core_H(\lambda)$ and
  \[f_H(\theta)=\frac{|N:\core_H(\lambda)|}{\sqrt{|N:Z_\lambda|}}.
  \]
  
\end{enumerate}
\end{lemma}
\begin{proof}
\noindent (1) Set $K=\ker(\lambda)$ and regard $\lambda$ as a character of $N'/K$.
Then $\lambda$ has $|Z_\lambda:N'|$ extensions to $Z_\lambda/K$. Let $\mu$ be one of them and let $\theta\in\Irr(N\mid\mu)$.
Note that $|N'/K|=q$. \cite[Problem~2.13] {isaacsCharacterTheoryFinite1976} gives $\theta(1)^2=|N:Z_\lambda|$.
Since $\mu^N(1)=|N:Z_\lambda|$, $\mu^N=\theta(1)\theta$ and $\theta_Z=\theta(1)\mu$.
Hence $|\Irr(N\mid\lambda)|=|Z_\lambda:N'|$.

Set $S=C_H(N')$. Since $H/S$ acts fixed-point-freely on $N'$, we have $H_\lambda=S$. 
Thus $Z_\lambda$ is $S$-invariant. 
For $\theta\in\Irr(N\mid\lambda)$ and $s\in S$ we have $(\theta^s)_Z=(\theta_Z)^s=\theta(1)\mu^s$.
Hence $H_\theta=S_\theta=S_\mu$. By \cite[Corollary~13.30]{isaacsCharacterTheoryFinite1976} there exists
 a $S$-invariant $\theta_0\in\Irr(N\mid\lambda)$.
 By the preceding paragraph we may assume that $\mu_0^N=\theta_0(1)\theta_0$. 
 Then 
 \[\lambda^Z=\sum_{v\in\Irr(Z/N')}\mu_0v. \]
 Consequently, $H_\theta=S_\theta=S_{\mu_0v}=S_v$.
Since $S$ acts fixed-point-freely on $Z/N'$,  $H_\theta=S$ if and only if $\theta=\theta_0$.\\

\noindent (2) Notice that 
\[
[\core_H(\theta),N]\le\core_H(\theta)\cap N'=\core_H(\lambda).
\]
Since $Z(N/\core_H(\lambda))=N'/\core_H(\lambda)$,  $\core_H(\theta)\le N'$. 
Then $\core_H(\theta)=\core_H(\lambda)$. Since $|N': \ker(\lambda)|=q$,
\cite[Problem~2.13]{isaacsCharacterTheoryFinite1976} yields $\theta(1)^2=|N:Z_\lambda|$. Hence
\[
  f_H(\theta)=\frac{|N:\core_H(\lambda)|}{\sqrt{|N:Z_\lambda|}}.
\]
\end{proof}

\begin{thm}\label{thm:case4}
	Assume that $G$ is not a Frobenius group.
	Then $|\codnl(G)|=2$ if and only if $G$ belongs to family~\textup{(\ref{fam:non-frobenius})}.
\end{thm}
\begin{proof}

For groups with $|\codnl(G)|=2$, Lemmas~\ref{case2Nabelian2} and~\ref{specialN}(1)
give the following two cases.
Put $S=C_H(N')$, $d=\ord_{|H|}(q)$, and $e=\ord_{|H:S|}(q)$, with $e=1$ if $S=H$.\\

\noindent Case 1. $H_\theta=S$ for all $\theta\in\Irr_1(N)$.\\
Lemma~\ref{oneS} gives $Z(N/\ker\lambda)=N'/\ker\lambda\cong C_q$ for all $\lambda\in\Irr(N')^\#$. 
Thus $N$ is semi-extraspecial. Setting $|N:N'|=q^{2a}$, \cite[Lemma 2.1]{zengFiniteGroupsNonprimepower2025} 
yields that $\theta(1)^2=|N:N'|=q^{2a}$ for all $\theta\in\Irr_1(N)$. Lemma \ref{specialN} (1) implies that 
\[
q^k=f_H(\theta)=\frac{|N:\core_H(\theta)|}{\theta(1)}.
\]
Corollary \ref{cor:special} and Lemma \ref{oneS} (2) gives that 
\[
|N':\core_H(\lambda)|=|N':\core_H(\theta)|=q^{k-a}
 \]
for all $\lambda\in\Irr(N')^\#$.
Lemma~\ref{lem:homogeneous-orbit-kernels} shows that $N'$ is a homogeneous $\F_q[H/S]$-module 
and $q^{k-a}=|N':\core_H(\lambda)|=q^e$. Therefore $G$ belongs to 
family~\textup{(\ref{fam:non-frobenius-semi-extraspecial})} and $\codnl(G)=\{q^d,\;|S|\,q^{a+e}\}.$

Conversely, assume that $G$ belongs to family~\textup{(\ref{fam:non-frobenius-semi-extraspecial})} and 
set $|N:N'|=q^{2a}$. Let $\chi\in\Irr_1(G)$ and let $\theta$ be an irreducible
constituent of $\chi_N$. If $\theta(1)=1$, then, since $H$ acts fixed-point-freely on $N/N'$, 
the Proposition \ref{prop:codchi} gives $\cod(\chi)=q^d$. If $\theta(1)>1$. 
Lemma \ref{oneS} and \ref{lem:homogeneous-orbit-kernels} gives that $H_\theta=S$ and $f_H(\theta)=q^{a+e}$.
Proposition~\ref{prop:codchi} now gives
\[
\cod(\chi)=f_H(\theta)\,|H_\theta|=q^{a+e}|S|.
\]
Therefore $\codnl(G)=\{q^d,|S|q^{a+e}\}$.\\

\noindent Case 2. There exists a $\theta\in\Irr_1(N)$ such that $H_\theta=1$.\\
Let $\mu$ be an irreducible constituent of $\theta_{N'}$.
By Lemma~\ref{oneS}, there exists $\theta_0\in\Irr(N\mid\mu)$ such that
$H_{\theta_0}=S$, and
\[
f_H(\theta)=f_H(\theta_0)
=\frac{|N:\core_H(\mu)|}{\sqrt{|N:Z_\mu|}}.
\]
Lemma~\ref{specialN}(1) gives that
$f_H(\theta)=q^d$ and $f_H(\theta_0)=q^k$. Hence $k=d$ and 
$\codnl(G)=\{q^d,|S|q^d\}$. It follows that
$f_H(\varphi)=q^d$ for every nonprincipal $\varphi\in\Irr(N)$.
Lemma~\ref{oneS} also yields $|Z_\mu:N'|>1$, so
$|N:Z_\mu|<|N:N'|$. It follows that
\[
q^d
=\frac{|N:N'|\,|N':\core_H(\mu)|}{\sqrt{|N:Z_\mu|}}
>\sqrt{|N:N'|}.
\]
Lemma~\ref{case2Nabelian2} shows that $N/N'$ is a homogeneous $\F_q[H]$-module.
Set $|N:N'|=q^{rd}$ with $r\ge1$. The preceding inequality gives
$rd/2<d$, whence $r=1$. Thus $|N:N'|=q^d$, and $N/N'$ is an irreducible $\F_q[H]$-module. 
Now let $1\ne\lambda\in\Irr(N')$ and $\varphi\in\Irr(N\mid\lambda)$.
 Lemma~\ref{oneS} yields
\[
q^d=f_H(\varphi)
=\frac{|N:\core_H(\lambda)|}{\sqrt{|N:Z_\lambda|}}
=\frac{q^d|N':\core_H(\lambda)|}{\sqrt{|N:Z_\lambda|}}.
\]
Thus $|N:Z_\lambda|=|N':\core_H(\lambda)|^2$ for all $1\ne\lambda\in\Irr(N')$.

Let $M$ be an arbitrary maximal subgroup of $N'$. There exists a
$\lambda\in\Irr(N')$ with $\ker\lambda=M$. Set 
\[|N':\core_H(\lambda)|=q^{b_M},\qquad D=N/M.\]
Then Lemma~\ref{specialN}(2) gives $D'=\Phi(D)\cong C_q$. 
Since $S$ centralizes $N'$, it stabilizes $M$ and hence acts on $D$.
As $C_{D/D'}(S)=1$ and $S$ centralizes $D'$, we have $C_{Z(D)}(S)=D'$.
The coprime action of $S$ on the abelian $q$-group $Z(D)$ therefore yields
\[
Z(D)=C_{Z(D)}(S)\times[Z(D),S]=D'\times A,
\qquad A=[Z(D),S].
\]
Since $A\cap D'=1$ and $D/D'$ is elementary abelian, both $A$ and $Z(D)$ are elementary abelian. 
Let $E_M/D'$ be a complement to $Z(D)/D'$ in $D/D'$. Then
\[
D=E_MZ(D),\qquad E_M\cap Z(D)=D'.
\]
Thus $E_M'=D'$ and $Z(E_M)=E_M\cap Z(D)=D'$.
Moreover, $E_M^q\le D^q\le\Phi(D)=D'$, so
$\Phi(E_M)=E_M'E_M^q=D'$. Hence $E_M$ is an extraspecial $q$-group.
Since $Z(D)=D'\times A$, we obtain $D=E_M\times A$.
Furthermore,
\[
|D:Z(D)|=|N:Z_\lambda|
=|N':\core_H(\lambda)|^2=q^{2b_M}.
\]
As $|D'|=q$ and $|D:D'|=q^d$, it follows that
\[
|E_M|=q^{2b_M+1},\qquad |A|=q^{d-2b_M}.
\]
Consequently,
\[
N/M\cong E_M\times C_q^{d-2b_M}.
\]
For $M=\ker\mu$, we have $|Z_\mu:N'|>1$, so $A\ne1$ and hence
$d-2b_M>0$. Together with Lemma~\ref{specialN}(2), this proves that
$G$ belongs to family~\textup{(\ref{fam:non-frobenius-degenerate})}.

Conversely, assume that $G$ belongs to family~\textup{(\ref{fam:non-frobenius-degenerate})}.
Let $\chi\in\Irr_1(G)$ and let $\theta$ be an irreducible
constituent of $\chi_N$. If $\theta(1)=1$, then $\core_H(\theta)\ge N'$. Since $N/N'$ is an irreducible 
$\F_q[H]$-module, we have $\core_H(\theta)=N'$. As $H$ acts fixed-point-freely on $N/N'$, 
the Proposition \ref{prop:codchi} gives
\[
\cod(\chi)=f_H(\theta)\,|H_\theta|=q^d.
\]
Now suppose that $\theta$ is nonlinear. 
The irreducibility of $N/N'$ implies that $Z(N/K)=N'/K$. Lemma~\ref{oneS} gives
\[
f_H(\theta)=\frac{|N:\core_H(\lambda)|}{\sqrt{|N:Z_\lambda|}}.
\]
By the definition of family~\textup{(\ref{fam:non-frobenius-degenerate})},
\[
|N:Z_\lambda|=|E_L:Z(E_L)|=q^{2b_L}=|N':\core_H(\lambda)|^{2}.
\]
This implies that $f_H(\theta)=|N:N'|=q^d$. By Lemma~\ref{oneS} again, if $\theta=\theta_0$, then
\[
\cod(\chi)=f_H(\theta_0)\,|H_{\theta_0}|=q^d|S|;
\]
while if $\theta\neq\theta_0$, then $\cod(\chi)=f_H(\theta)=q^d$.
Thus $\codnl(G)=\{q^d,\;q^d|S|\}$.

\end{proof}

\section{Proof of main results}\label{sec:remaining-cases}

\begin{lemma}\label{lem:frob-module}
	Let $G = N \rtimes R$ be a Frobenius group with abelian kernel $N$ and
	cyclic complement $R = \langle x \rangle$, $|R| = m > 1$.
	Let $V \neq 0$ be a finite-dimensional $\F_r[G]$-module with $r \nmid |N|$,
	$N$ acting faithfully on $V$, and $C_V(N) = 0$. Then:
	\begin{enumerate}[label=(\arabic*)]
		\item There exists $v \in V \setminus \{0\}$ such that $C_N(v) = 1$.
		\item If $k = \dim_{\F_r} C_V(R)$, then $\dim_{\F_r} V = mk$ and $k > 0$.
		      \textup{(This part does not require $r \nmid m$.)}
	\end{enumerate}
\end{lemma}
\begin{proof}
	Since $r\nmid |N|$, Maschke's theorem makes $V$ a faithful completely reducible $\F_r[N]$-module. As $N$ is abelian, part~(1) follows from~\cite[Proposition~2]{wolfGroupActionsNonvanishing2020}.

	Apply~\cite[Theorem~2.7(a)]{khukhroFrobeniusGroupsFixedPoints2014} to the action of $N\rtimes R$ on the additive group of $V$. The hypothesis $C_V(N)=0$ gives
	$$
	|V|=|C_V(R)|^{|R|}=r^{mk}.
	$$
	Thus $\dim_{\F_r}V=mk$, and $V\neq0$ implies $k>0$. This application does not require $r\nmid m$.
\end{proof}

\begin{lemma}\label{max}
Let $G$ be a nonabelian finite group and $\chi \in\Irr(G)$ be nonlinear such that $\cod(\chi)=\max\codnl(G)$. If $Z(G/\ker\chi)=1$, then $\ker\chi\le G'$.
\end{lemma}
\begin{proof}
Let $\lambda\in\Irr(G/G')$. Then $\chi\lambda \in \Irr(G)$. If $g\in \ker\chi\lambda$,
 then $\chi(g)=\lambda(g)^{-1}$.
$g\in Z(\chi)$. Since $Z(G/\ker\chi)=1$, we have $g\in \ker\chi$. Then $\lambda(g)=1$. 
It is clearly that $\ker\chi\cap\ker\lambda \subseteq \ker\chi\lambda$. 
Thus $\ker\chi\lambda = \ker\chi\cap\ker\lambda$. Then
\[\cod(\chi\lambda) = \frac{|G:\ker\chi\lambda|}{\chi\lambda(1)} = \frac{|G:\ker\chi\cap\ker\lambda|}{\chi(1)} = \cod(\chi)|\ker\chi:\ker\chi\cap\ker\lambda|.\]
Since $\cod(\chi)$ is maximal among nonlinear characters, we must have $|\ker\chi:\ker\chi\cap\ker\lambda| = 1$, so $\ker\chi \subseteq \ker\lambda$. This holds for all $\lambda \in \Irr(G/G')$, hence $\ker\chi \le G'$.
\end{proof}

\begin{lemma}\label{prime}
Let $G$ be a finite group such that $h(G)=3$ and $|\codnl(G)| = 2$. Then $G/G'$ has prime order.
\end{lemma}
\begin{proof}
	Suppose that $\codnl(G)=\{a,b\}$ where $a < b$. Let $D$ be a maximal normal subgroup of $G$ such that $h(G/D)=3$. Write $H=G/D$. By Corollary \ref{hG}, $\codnl(H)=\codnl(G)$.
	The minimality of $H$ implies it has unique minimal normal subgroup, say $V$. Since $\Phi(H)\leq F(H)$, we have $\Phi(H) = 1$. Thus $F(H) = V$.
	Then
	\[
	H=V\rtimes X\]
    where X acts faithfully and irreducibly on V. It is clear that $h(X)=2$, $C_H(V)=V$ and $Z(H)=1$. By Lemma~\ref{cod1}, 
	\[X=X'\rtimes R
	\] is a Frobenius group with kernel $N$ and complement $R$, where $N$ is an elementary abelian Sylow $q$-group of $X$ and $R$ is a cyclic group of order $t$.
	Moreover $\cod(X)=\{q^d\}$ for some integer $d\ge 1$. By Lemma \ref{lem:sol}, $\cod(X)=\cod(G/V)=\{a\}$. Thus $q^d = a$.
    
	Let $|V|=r^n$ for some prime $r$ and integer $n \ge 1$. If $r=q$, then $E$ has fixed points on $V$, contradicting the irreducibility of $X$ on $V$. Therefore, $r \ne q$.
	Since $C_V(E)$ is a $X$-invariant subspace of $V$ and $X$ acts irreducibly on $V$, we must have $C_V(E) = 0$.
	Let $\psi\in \Irr(H\mid V)$. Then $\psi$ is faithful. By Ito's theorem, $\psi(1)$ divides $|H:V|$. Thus
	\[ |V|\mid\cod(\psi)=\frac{|H|}{\psi(1)}.
	\]Since $r\ne q$, we have $\cod(H\mid V) = \{b\}$. 

	Let $1\neq \lambda \in \Irr(V)$. By Clifford's theorem and \cite[Corollary 6.28]{isaacsCharacterTheoryFinite1976}, there exists $\mu\in \Irr(V\rtimes X_\lambda)$
	such that $\mu_V = \lambda$ and $\mu^H \in \Irr(H)$. Since $\mu^H \in \Irr(H\mid V)$, we have
	\[
	b=\cod(\mu^H)=\frac{|H|}{|H:V\rtimes X_\lambda|}=|V||X_\lambda|.
	\] Hence $X_\lambda$ has same order $s$ for all $1\neq \lambda \in \Irr(V)$. In other words, for $1\neq v \in V$, $|C_X(v)| = s$. By Lemma \ref{lem:frob-module} (1), 
	there exists a nontrivial  $\lambda \in \Irr(V)$ such that $N_\lambda$=1. Thus $s\mid|R|=t$. Then by Lemma \ref{lem:frob-module} (2),
	$C_V(R)\neq 0$. Thus $t\mid s$, and then $s = t$. Since $(t,|N|)=1$, we have $N_\lambda = 1$. It follows that $N$ acts half-regularly on $V\setminus\{1\}$.
	Thus $N$ has a faithful irreducible $\F_r[N]$-module. By \cite[Lemma 0.5]{manzRepresentationsSolvableGroups1993}, $|N|=q$. It is follows that $H'=V\rtimes N$. Let $R=R_1, R_2, \ldots, R_q$ be the all complements of $N$ in $X$. 
	If there are two complements has same nontrivial fixed point on $V\setminus\{1\}$,  we may assume that
	$1\neq v \in C_V(R_1) \cap C_V(R_2)$. Then $R_1\leq C_X(v)$ and $R_2\leq C_X(v)$. Since $|C_X(v)| =  t = |R_1| = |R_2|$, we have $R_1 = C_X(v) = R_2$.
	Then $C_V(R_1) = C_V(R_2)$. Let $\dim C_V(R) = k$. Lemma~\ref{lem:frob-module}(2) yields $\dim(V)=tk$. From above partition of $V$, we have
    \[q=\frac{r^{tk}-1}{r^k-1}.
	\]
	If $t=uv$ where $u$ and $v$ are two integers greater than 1, then 
	  \[q=\frac{r^{uvk}-1}{r^k-1}=\frac{r^{uvk}-1}{r^{uk}-1} \cdot \frac{r^{uk}-1}{r^k-1},
	  \]
	  which is a product of two integers greater than 1. This contradicts the fact that $q$ is prime. Therefore, $t$ must be prime.

	  Let $\psi\in \Irr(H\mid V)$. Recall that $H=G/D$. we have $\ker(\psi)$=D and $\cod(\psi)=b=\max\codnl(G)$.
	  Notice that $Z(H)=Z(G/D)=1$. Lemma~\ref{max} therefore gives $D=G'$. Then
	  \[ |G:G'|=|G/D:G'/D|=|H:H'|=t.
	  \] 
\end{proof}

\begin{proof}[Proof of Theorem~\ref{thm:classification}]
Let $G$ be a finite group of non-prime-power with $|\codnl(G)|=2$.
Then $h(G)\le 3$ by Lemma \ref{hG}, and the case $h(G)\le 2$ is covered by
Lemma \ref{nil} and Theorems \ref{thm:case1}, \ref{thm:case2}, \ref{thm:case3} and \ref{thm:case4}. 
We therefore assume that $h(G)=3$. Lemmas  \ref{prime} and \ref{lem:nilone}(2) then yields
$\cod(G)=\{1,t\}\cup\codnl(G)$. Hence \cite[Theorem 4.4] {zengFiniteGroupsNonprimepower2025} shows that
$h(G)=3$ if and only if $G$ belongs to family (8).
\end{proof}

We construct the $G_0$ in the Table~\ref{tab:families} and verify that it satisfies the conditions of that family (\ref{fam:non-frobenius-degenerate}).

\begin{example}\label{ex:G0}
Let $Q=\langle x,y\rangle$ be the quaternion group of order $8$, so that $x^4=1$, $x^2=y^2$, and $y^{-1}xy=x^{-1}$. Put $z=x^2$, and let $\tau$ be the automorphism of $Q$ defined by $\tau(x)=y$ and $\tau(y)=xy$; then $\tau$ has order $3$. For $i=1,2,3$, let $Q_i=\langle x_i,y_i\rangle$ be a copy of $Q$, put $z_i=x_i^2$, and set
\[
N_0=(Q_1\times Q_2\times Q_3)/\langle z_1z_2z_3\rangle.
\]
The assignment $(a_1,a_2,a_3)\mapsto(\tau(a_3),a_1,a_2)$ is an automorphism of $Q_1\times Q_2\times Q_3$ of order $9$ whose cube acts as $\tau$ on each factor; it fixes $z_1z_2z_3$. Hence it induces an automorphism $\alpha$ of $N_0$ of order $9$. Put $H=\langle\alpha\rangle$ and
\[
G_0=N_0\rtimes H.
\]
Then $H\cong C_9$ and $|G_0|=2^8\cdot 3^2=2304$.
\end{example}

We verify that $G_0$ belongs to family~\textup{(\ref{fam:non-frobenius-degenerate})} with $q=2$. Throughout, $\bar g$ denotes the image in $N_0$ of an element $g\in Q_1\times Q_2\times Q_3$.

Each $Q_i$ has derived subgroup, Frattini subgroup, and centre equal to $\langle z_i\rangle$, and $Q_i/\langle z_i\rangle\cong C_2^2$. For $g\in Q_1\times Q_2\times Q_3$, the subgroup $[g,Q_1\times Q_2\times Q_3]$ is a product of subgroups of $\langle z_1\rangle$, $\langle z_2\rangle$, and $\langle z_3\rangle$; it lies in the diagonal $\langle z_1z_2z_3\rangle$ only when $g$ is central. Hence
\[
N_0'=Z(N_0)=\Phi(N_0)=\langle\bar z_1,\bar z_2\rangle\cong C_2^2,
\qquad
N_0/N_0'\cong C_2^6.
\]
Thus $N_0$ is a special $2$-group, and $H$ is a cyclic $2'$-group.

Next, $\alpha(\bar z_1)=\bar z_2$ and $\alpha(\bar z_2)=\bar z_3=\bar z_1\bar z_2$. In the basis $(\bar z_1,\bar z_2)$, the action of $\alpha$ on $N_0'$ is given by the matrix
\[
\begin{pmatrix}0&1\\1&1\end{pmatrix},
\]
which has order $3$ and no nonzero fixed vector. Hence $S=C_H(N_0')=\langle\alpha^3\rangle\cong C_3$, and $H/S\cong C_3$ acts fixed-point-freely on $N_0'$.

We identify $N_0/N_0'$ with $W_1\oplus W_2\oplus W_3$, where $W_i=Q_i/\langle z_i\rangle\cong C_2^2$. The automorphism $\alpha$ sends $W_1$ to $W_2$, $W_2$ to $W_3$, and $W_3$ to $W_1$, the last map being induced by $\tau$. For $3\nmid k$, the automorphism $\alpha^k$ moves $W_1$ to $W_2$ or $W_3$, while $\alpha^{3j}$ acts on every $W_i$ as $\tau^j\ne1$ for $j=1,2$. Thus $N_0/N_0'$ is a faithful $\F_2[H]$-module of dimension $6$. The irreducible $\F_2$-modules of $C_9$ have dimensions $1$, $2$, and $6$, and $S$ acts trivially on those of dimension $1$ and $2$. Since $\alpha^3$ has no nonzero fixed vector on $N_0/N_0'$, every nonzero submodule has a $6$-dimensional constituent; as $\dim N_0/N_0'=6$, the module $N_0/N_0'$ is irreducible. In particular $d=\ord_9(2)=6$, and $H$ acts fixed-point-freely on $N_0/N_0'$.

Since $H/S\cong C_3$ acts irreducibly on $N_0'$, the only $H$-invariant subgroups of $N_0'$ are $1$ and $N_0'$. Hence $\core_H(M)=1$ for each of the three maximal subgroups $M$ of $N_0'$, so
\[
|N_0':\core_H(M)|=|N_0'|=4=2^2,
\]
and $b_M=2$. Thus $2b_M=4\le 6=d$ and $d-2b_M=2>0$. For $M=\langle\bar z_1\rangle$, the relations $\bar z_1=1$ and $\bar z_1\bar z_2\bar z_3=1$ give $\bar z_2\bar z_3=1$, so
\[
N_0/M\cong (Q_1/\langle z_1\rangle)\times \bigl((Q_2\times Q_3)/\langle z_2z_3\rangle\bigr)\cong C_2^2\times(Q_8*Q_8),
\]
where $Q_8*Q_8$ is the central product of two copies of $Q_8$, an extraspecial group of order $2^5=2^{2b_M+1}$. The other two maximal subgroups give the same decomposition. Therefore
\[
N_0/M\cong E_M\times C_2^{d-2b_M},
\]
with $E_M\cong Q_8*Q_8$ extraspecial.

All conditions of family~\textup{(\ref{fam:non-frobenius-degenerate})} hold for $G_0$ with $q=2$, $d=6$, and $|S|=3$. The proof of Theorem~\ref{thm:case4} shows that every group in this family has nonlinear codegrees $q^d$ and $|S|q^d$. Hence
\[
\codnl(G_0)=\{2^6,\,3\cdot 2^6\}=\{64,\,192\}.
\]
The nonlinear irreducible characters of $G_0$ have degrees $9$, $12$, and $36$, with multiplicities $7$, $3$, and $1$, and codegrees $64$, $192$, and $64$, respectively.

\bibliographystyle{plainurl}
\bibliography{ref}

\end{document}